\documentclass[12pt]{article}
\usepackage{amsthm,amsmath}
\usepackage{amscd}
\usepackage{amssymb}
\usepackage{hyperref}
\usepackage[all]{xypic}
\usepackage{mathtools}
\usepackage{booktabs,array,tabularx,longtable,multirow}
\usepackage[utf8]{inputenc}
\usepackage{enumerate}
\newtheorem{lemma}{Lemma}[section]
\newtheorem{corollary}[lemma]{Corollary}

\newtheorem{theorem}[lemma]{Theorem}
\newtheorem{proposition}[lemma]{Proposition}

\usepackage[utf8]{inputenc} 

\def\includegraphics{}

\usepackage{tikz,xcolor,hyperref}

\definecolor{lime}{HTML}{A6CE39}
\DeclareRobustCommand{\orcidicon}{
	\begin{tikzpicture}
		\draw[lime, fill=lime] (0,0)
		circle[radius=0.16]
		node[white]{{\fontfamily{qag}\selectfont \tiny \.{I}D}};
	\end{tikzpicture}
	\hspace{-2mm}
}
\foreach \x in {A, ..., Z}{%
	\expandafter\xdef\csname orcid\x\endcsname{\noexpand\href{https://orcid.org/\csname orcidauthor\x\endcsname}{\noexpand\orcidicon}}
}

\usepackage{amscd}
\usepackage{amsmath,amssymb,mathrsfs}
\usepackage{hyperref}
\usepackage[all]{xypic}
\usepackage{times}
\usepackage{inputenc}
\usepackage{titlesec}

\allowdisplaybreaks[1]
\allowdisplaybreaks[4]

\usepackage{amsthm}
\usepackage{multirow}
\usepackage{array}
\usepackage{tabularx}
\usepackage[figuresright]{rotating}
\usepackage{bm}

\advance\headheight1.15pt

\newcommand{\A}{\mathrm{A}}\newcommand{\AGL}{\mathrm{AGL}} \newcommand{\AGaL}{\mathrm{A\Gamma L}}  \newcommand{\Aut}{\mathrm{Aut}}
  
  \newcommand{\calB}{\mathcal{B}}

    \newcommand{\GF}{\mathrm{GF}} \newcommand{\GL}{\mathrm{GL}}

\newcommand{\M}{\mathrm{M}}

  \newcommand{\PGL}{\mathrm{PGL}} \newcommand{\PGaL}{\mathrm{P\Gamma L}}     \newcommand{\PSL}{\mathrm{PSL}}

 \newcommand{\SL}{\mathrm{SL}}

\renewcommand{\mod}{\mathrm{mod}\,}

\newcommand{\Fix}{\mathrm{Fix}}

\begin{document}
	
	\baselineskip=16pt
	\title{\fontsize{15}{0}\selectfont On the Cameron-Praeger Conjecture (II)}
	\author{\fontsize{11}{0}\selectfont
		Zheng Huang$^{a,b}$,~~Weijun Liu$^{c,d}$,~~Ximin Wang$^{*,a,b}$
		\\
	\fontsize{10}{0}\it{} 
	\\ \fontsize{10}{0}\it{  $^{a}$School of Mathematics and Statistics, Hunan University of Science and Technology,}
	\\ \fontsize{10}{0}\it{ Xiangtan, Hunan, 411201, China}
	\\ \fontsize{10}{0}\it{  $^{b}$Hunan Provincial University Key Laboratory of Multidimensional System Analysis and Intelligent Computing,}
	\\ \fontsize{10}{0}\it{ Xiangtan, Hunan, 411201, China}
	\\ \fontsize{10}{0}\it{  $^{c}$College of General Education, Guangdong University of Science and Technology,}
	\\ \fontsize{10}{0}\it{ Dongguan, Guangdong, 523083, China}
	\\ \fontsize{10}{0}\it{  $^{d}$School of Mathematics and Statistics, Central South University,}
	\\ \fontsize{10}{0}\it{ Changsha, Hunan, 410083, China}
	}
	
	\date{}
	\maketitle
	\thispagestyle{empty}
	\begin{center}
		
		\textbf{\underline{ABSTRACT}}
	\end{center}
	\ \ \ \ \
	A long-standing and far-reaching conjecture of Cameron and Praeger (1993) asserts that no non-trivial block-transitive $6$-$(v,k,\lambda)$ designs exist.
	Building on Huber’s work (J. Comb. Theory Ser.A 117, 196–203, 2010), we establish that the Cameron–Praeger conjecture holds in the Steiner case.
	In this paper, we further prove that if the automorphism group is an affine primitive group and $\lambda$ not divisible by 4, then the Cameron-Praeger conjecture holds.
	We also prove that if the automorphism group is an almost simple primitive group and $\lambda$ is 2 or a power of an odd prime, then the conjecture holds.
	In summary, the Cameron-Praeger conjecture holds when $\lambda$ is a power of an odd prime or $\lambda=2$.

	\begin{flushleft}
	\end{flushleft}
	\begin{flushleft}
	\end{flushleft}
	
	\let\thefootnote\relax\footnote{$^*$Corresponding Author}
	\let\thefootnote\relax\footnote{ Zheng Huang: huangzhengmath@163.com}
	\let\thefootnote\relax\footnote{Ximin Wang: wxm240325@163.com}
	\let\thefootnote\relax\footnote{ Weijun Liu:
	wjliu6210@126.com}
	\vspace{1cm}

	\section{Introduction} \label{sec1}

	\ \ \  \ \ \ A $t$-$(v,k,\lambda)$ design  $\mathcal{D}= (\mathcal{P},\mathcal{B})$  is an incidence structure consisting of a set $\mathcal{P}$ of $v$ \emph{points} and a set $\mathcal{B}$ with $k$-subsets of $\mathcal{P}$ called \emph{blocks}  such that, each block in $\mathcal{B}$ has size $k$, and each $t$-subset of $\mathcal{P}$ lies in exactly $\lambda$ blocks from $\mathcal{B}$.
	An {\it automorphism} of $\mathcal{D}$ is a permutation of the points which preserves the blocks.
	The set of all automorphisms of $\mathcal{D}$ under the composition of permutations forms a group, denoted by $\Aut(\mathcal{D})$.
	If $G\leq\mathrm{Aut}(\mathcal{D})$, then $G$ is called  an {\it automorphism group} of $\mathcal{D}$.
	$\mathcal{D}$ is {\it $G$-block-transitive} if $G$ acts transitively on the blocks, and we also say $G$ is {\it  block-transitive}.
	
	In 2002, renowned permutation group expert Praeger (a Fellow of the Australian Academy of Sciences) delivered a 45-minute invited lecture at the International Congress of Mathematicians, systematically introducing research on finite permutation groups and block designs.
	To date, the classification of block designs with certain transitivity properties in their automorphism groups remains an active topic in algebraic combinatorics.
	The conjecture proposed by Cameron and Praeger \cite{Cameron1} in 1993 that {\bf no non-trivial 6-design is transitive on blocks} (the famous {\bf Cameron-Praeger Conjecture})—has become a shining star in this field, attracting widespread attention from permutation group scholars.
	
	The Cameron-Praeger conjecture is essentially a conjecture about the upper bound on $t$ for non-trivial block-transitive $t$-designs.
	Since block-transitive 5-designs do exist, proving that no block-transitive 6-design exists would establish that the upper bound is 5.
	In \cite{Cameron1}, Cameron and Praeger also gave an important result for the study of block-transitive designs.
	They proved that for $t$-design $\mathcal{D}$ with $t\geq2$, if $G\leq\Aut(\mathcal{D})$ acts block-transitively on $\mathcal{D}$, then $G$ acts point $\left\lfloor\frac{t}{2}\right\rfloor$-homogeneously on $\mathcal{D}$.
	According to this conclusion, when $t=6$, all $G$-block-transitive $6$-design are point $3$-homogeneously.
	Therefore, research on the Cameron-Praeger conjecture will focus on finite 3-homogeneous permutation groups.
	
	Up to now, progress on the Cameron-Praeger conjecture has been relatively slow.
	Huber \cite{Huber1} treated  $6$-$(v,k,1)$ designs and reduced their possible block-transitive groups to particular projective semilinear groups in characteristics two and three.
	Our recent work \cite{Wang2} has already completes the remaining cases left by Huber and gives a full resolution of the Steiner case of the Cameron–Preager conjecture.
	Chen and Liu \cite{Chen} proved nonexistence when $k\leq100$, without restricting the index.
	Tan, Liu and Chen \cite{Tan} extended the bound to $k\leq10000$ when the block-transitive group is almost simple.
	More recently, Wang, Huang, and et al \cite{Wang1} proved that a block-transitive
	$6$-$(v,k,2)$ design does not exist under the additional assumption $k\mid v$.
	These results suggest that the case of small index provides a useful setting in which to examine the remaining structural obstructions.
	
	In this paper, we build on previous work to investigate the Cameron-Praeger conjecture further and obtain the following results.
	
\begin{theorem}\label{Mainth}
	Let $\mathcal{D}$ be a non-trivial $6$-$(v,k,\lambda)$ design with $G\leq\Aut(\mathcal{D})$.
	Then the Cameron-Praeger conjecture holds under the following additional conditions:
	
	\begin{enumerate}[{\rm(i)}]	
		\item  If $G$ is of almost simple type, where $\lambda$ is a prime or a power of an odd prime.
		
		\item  If $G$ is of affine type, where $\lambda$ is odd or $\lambda\equiv2~(\mod~4)$.
		
	\end{enumerate}
	
\end{theorem}
	Since neither \(2\) nor any odd prime power is divisible by \(4\), the two cases of Theorem \ref{Mainth} yield the following corollary.
	
\begin{corollary}
	Let $\mathcal{D}$ be a non-trivial $6$-$(v,k,\lambda)$ design with $G\leq\Aut(\mathcal{D})$.
	Then the Cameron-Praeger conjecture holds when $\lambda$ is a power of an odd prime or $\lambda=2$.
\end{corollary}
	
	\section{Preliminaries}\label{sec2}

	Let $\mathcal D=(\mathcal{P},\mathcal{B})$ be a simple non-trivial $6$-$(v,k,\lambda)$ design, where $\mathcal{P}$ denotes the point set and $\calB$ the block set.
	
	For background on the elements and subgroup structure of $\PSL(2,q)$, we refer the reader to Dickson \cite{Dickson},
	Moore \cite{Moore}, Huppert \cite{Huppert} and Suzuki \cite{Suzuki}.
	We write $C_n$ for a cyclic group of order $n$ and $E_{p^u}$ for an elementary abelian group of order $p^u$, where $p$ is prime.
	A semidirect product with normal subgroup $N$ and complement $K$ is written $N:K$.
	For the number-theoretic notation and results used in this paper, we refer the reader to \cite{Tattersall}.
	Let $p$ be a prime and $n$ a positive integer, $\nu_p(n)$ is the $p$-adic valuation of $n$.
	$\gcd(a,n)=1$ means that the greatest common divisor of integers $a$ and $n$ is $1$.
	And when $\gcd(a,n)=1$, $\operatorname{ord}_n(a)$ denotes the multiplicative order of $a$ modulo $n$.

	We write $I_n$ for the $n\times n$ identity matrix and
	$E_{ij}$ for the matrix unit with $1$ in position $(i,j)$ and $0$ elsewhere.
	
	Our research is based on the classification theorem for finite 3-homogeneous permutation groups.
	Let $G$ be a finite 3-homogeneous permutation group on a set $\mathcal{P}$.
Then $G$ is of one of the following two types \cite{kantor}:
	
	\noindent \textbf{(A)}
	Affine type: There is a regular $T \trianglelefteq G$. $T$ is an elementary abelian group of order $v=2^d$. We identify $G$ with a group of affine transformations on the vector space $V=\mathbb{F}_2^d$. Each such transformation is of the form
	\(
	x\mapsto x^g+u
	\)
	where $g\in G_0$ and $u\in V$.
	Then one of the following holds:
	\begin{enumerate}[{\rm(i)}]
		\item $G= \AGL(1,8),\AGaL(1,8), \AGaL(1,32)$;
		\item $G_0\rhd \SL(d,2),\ d\ge 2,\ v=q=2^d$;
		\item $G_0\cong \mathrm{A}_7,\ v=2^4$.
	\end{enumerate}
	
	\noindent \textbf{(B)}
	Almost simple type: There is a simple $N\trianglelefteq G$, and $N\leq G\leq\Aut(N)$. Specifically, the possibilities for $N$ and the degree $v$ are explicitly listed below.
	\begin{enumerate}[{\rm(i)}]
		\item $\M_v$ with $v\in \{11,~12,~22,~23,~24\}$;
		
		\item $\M_{11}$ with $v=12$;
		
		\item $\A_v$ with $v\leq 5$;
		
		\item $\PSL(2,q)$ with $v=q+1$ and $q=p^e>3$.
	\end{enumerate}
By a result of Cameron and Praeger \cite{Cameron1}, it suffices to consider the following two cases from the above list.

\begin{enumerate}
	\item[(i)] $G=\mathrm{AGL}(d,2)$ with $v=2^d$.
	\item[(ii)] $\PSL(2,q)\leq G\leq\mathrm{P\Gamma L}(2,q)$ with $v=q+1$, where $q$ is a prime power.
\end{enumerate}

\begin{lemma}{\rm\cite{Beth}}\label{lem:2.1}
	Let $\mathcal{D}=(\mathcal{P},\mathcal{B})$ be a non-trivial $t$-$(v,k,\lambda)$ design with $t\geq2$, then
	\begin{enumerate}[{\rm(1)}]
		\item $bk=vr$;
		
		\item ${v \choose t }\lambda=b{k \choose t}$;
		
		\item for a positive integer $1\leq s\leq t$, a $\mathcal{D}$ also is an $s$-$(v,k,\lambda_s)$ design, where $\lambda_s=\lambda\frac{\binom{v-s}{t-s}}{\binom{k-s}{t-s}}$.
	\end{enumerate}
\end{lemma}

\begin{corollary}\label{cor:2.2}
	Let $\mathcal{D}=(\mathcal{P},\mathcal{B})$ be a non-trivial $t$-$(v,k,\lambda)$ design, thus
	\begin{align*}
		\lambda \binom{v-s}{t-s}\equiv 0~(\mod~\binom{k-s}{t-s})
	\end{align*}
	for each positive integer $s\leq t$.
\end{corollary}

\begin{lemma}{\rm}\label{lem:2.3}\cite{Cameron1}
	Let $\mathcal{D}$ be a $t$-design with $t\geq2$.
	Then the following hold:
	\begin{enumerate}[{\rm(i)}]
		
		\item If $G\leq\Aut(\mathcal{D})$ acts block-transitively on $\mathcal{D}$,
		it follows that $G$ is point $\left\lfloor t/2\right\rfloor$-homogeneous on $\mathcal{D}$.
		
		\item If $G\leq\Aut(\mathcal{D})$ acts flag-transitively on $\mathcal{D}$,
		it follows that $G$ is point $\left\lfloor (t+1)/2\right\rfloor$-homogeneous on $\mathcal{D}$.
	\end{enumerate}
\end{lemma}



\begin{lemma}~\cite{Ray}\label{lem:2.4}
	The simple non-complete $6$-designs considered in this paper satisfy
	\begin{equation*}\label{eq:2-4}
		b\geq\binom{v}{3}.
	\end{equation*}
\end{lemma}

\begin{lemma}\cite{Peterson}\label{lem:2.5}
	If a group $G\leq\Aut(\mathcal{D})$ is transitive on the block set, then $G$ is transitive on the 3-element subsets of the point set, and
	\begin{equation*}\label{eq:strict-b}
		b>\binom v3.
	\end{equation*}
\end{lemma}

\begin{lemma}\label{lem:2.6}
	Suppose that $G$ is transitive on $\mathcal{B}$, and let $\mathcal{O}\subseteq\binom{X}{j}$ be a nonempty $G$-invariant family, where $0\leq j\leq6$. Then, for every block $B$,
	\begin{equation*}\label{eq:2-3}
		\left|\mathcal{O}\cap\binom{B}{j}\right|
		=|\mathcal{O}|\frac{\binom{k}{j}}{\binom{v}{j}}.
	\end{equation*}
\end{lemma}

\begin{proof}
	By block-transitivity and the invariance of $\mathcal{O}$, the left-hand side is independent of $B$; denote it by $u$. Counting the incident pairs with $J\in\mathcal{O}$ and $J\subseteq B\in\mathcal{B}$ gives $bu=|\mathcal{O}|\lambda_j$. Substitution from Lemma~\ref{lem:2.1} proves the result.
\end{proof}

\begin{lemma}\label{lem:2.7}
	\cite{Tan} A non-complete $6$-design of any design index cannot be block-transitive if its natural projective-line action satisfies $\operatorname{PSL}(2,q)\leq G\leq\operatorname{P\Gamma L}(2,q)$ and $k\leq10000$.
\end{lemma}

\section{Cameron-Praeger conjecture with $G$ is of almost simple type}\label{sec:3}

In this section, we consider the almost simple case of the Cameron-Praeger conjecture.

Let $\mathcal{D}=(\mathcal{P},\mathcal{B})$ be a non-trivial $G$-block-transitive $6$-$(v,k,\lambda)$.
According to Cameron and Praeger\cite{Cameron1}, for the case of almost simple type, we only need to consider the case $\PSL(2,q)\unlhd G\leq\PGaL(2,q)$.

And for this case, let $q=p^e$, $p$ is a prime number, and $e$ is an integer.
The point set of the possible design is the projective line over the field $\mathbb{F}_q$, that is, $v=q+1$.
Then, we obtain the following result:	

\begin{theorem}\label{th:3.1}
Let $G$ be a primitive group of almost simple type.
Then there is no non-trivial $G$-block-transitive $6$-$(v,k,\lambda)$ design with $\lambda$ is the power of odd prime or two.
\end{theorem}
	
Before proceeding with the proof of the theorem, we introduce notation for several parameters to make the subsequent exposition clearer.

Fix a block $B$, let $\delta=\gcd(2,q-1)$ and let $o(\PSL(2,q),\mathcal{B})$ be the number of $\PSL(2,q)$-orbits on $\mathcal{B}$.
And we define an integer $\gamma$ as follows.
We let $\gamma=\ell$, when
\begin{equation}\label{eq:1}
	\left\{\begin{aligned}
		&p=3,\quad e=\ell^s,\\
		&p=2,\quad e=\ell^s\text{ or }2\ell^s,
	\end{aligned}\right.
	\qquad \ell\geq7\text{ is prime},\quad s\geq1,
\end{equation}
Otherwise $\gamma = 1$.

Next, we give some parameter constraints required for the subsequent discussion.
\begin{lemma}\label{lem:3.2}
Let $\mathcal{D}$ be a non-trivial $6$-$(v,k,\lambda)$ design.
If $G\leq\Aut(\mathcal{D})$ acts block-transitively on $\mathcal{D}$ with $\PSL(2,q)\unlhd G\leq\PGaL(2,q)$.
Then the following parameter constraints hold:
\begin{enumerate}[{\rm(A)}]

\item $k\geq10001$, $v-k\geq10001$ and $q\geq20001$;

\item $b=o(\PSL(2,q),\mathcal{B})\frac{|\PSL(2,q)|}{|\PSL(2,q)_B|}$ and $o(\PSL(2,q),\mathcal{B})(k)_6=\delta \lambda (q-2)_3|\PSL(2,q)_B|$;

\item $o(\PSL(2,q),\mathcal{B})\mid\delta e$;

\item $\delta |\PSL(2,q)_B|<6~o(\PSL(2,q),\mathcal{B})$ and $(k)_6<6\lambda (q-2)_3$.
\end{enumerate}
\end{lemma}
\begin{proof}

By Lemma~\ref{lem:2.7} and replacing $\mathcal{D}$ with its complementary design,  we have
\begin{equation*}\label{eq:4}
		k\geq10001,\qquad v-k\geq10001,\qquad q\geq20001.
\end{equation*}
Since $\PSL(2,q)\unlhd G$ and $G$ is block-transitive, the $\PSL(2,q)$-stabilizers of any two blocks are conjugate under $G$, and every $\PSL(2,q)$-orbit on blocks has the same length $|\PSL(2,q)|/|\PSL(2,q)_B|$.
Combining this formula with Lemma~\ref{lem:2.1} and $|\PSL(2,q)|=(q+1)q(q-1)/\delta$, we obtain
\begin{equation*}
	b=o(\PSL(2,q),\mathcal{B})|\PSL(2,q)|/|\PSL(2,q)_B|,\qquad o(\PSL(2,q),\mathcal{B})(k)_6=\delta \lambda (q-2)_3 |\PSL(2,q)_B|.
\end{equation*}
Now, let $A=G/\PSL(2,q)$, and let $I$ be the image of $G_B$ in $A$.
Then $o(T,\mathcal{B})=[A:I]$, and $A\leq\operatorname{P\Gamma L}(2,q)/\PSL(2,q)\cong C_\delta\times C_e$.
In particular,
\begin{equation*}
	o(\PSL(2,q),\mathcal{B})\mid\delta e.
\end{equation*}
By Lemma  \ref{lem:2.5}, we have $b>\binom{q+1}{3}$,  then
\begin{equation*}
	\delta |\PSL(2,q)_B|<6~o(\PSL(2,q),\mathcal{B}),\qquad (k)_6<6\lambda (q-2)_3.
\end{equation*}
\end{proof}

\begin{lemma}\label{lem:3.3}
For every six-point set $S\subseteq \mathcal{P}$, its stabilizer satisfies $|\PSL(2,q)_S|\mid |\PSL(2,q)_B|\lambda$, then $6\mid |\PSL(2,q)_B|\lambda$.
Moreover,
\begin{enumerate}[{\rm(i)}]

\item if $q\equiv1\pmod4$, $12\mid |\PSL(2,q)_B|\lambda$;

\item if $q\equiv1\pmod8$, $24\mid |\PSL(2,q)_B|\lambda$.
\end{enumerate}
\end{lemma}

\begin{proof}
Let $\mathcal{O}=S^T$ be the orbit of $S$ under $\PSL(2,q)$.
By counting the elements of $\mathcal S$ in two ways, we obtain
\begin{equation*}
	\frac{|\PSL(2,q)|}{|\PSL(2,q)_S|}\lambda=\frac{|\PSL(2,q)|}{|\PSL(2,q)_B|}\sum_{i=1}^r |\mathcal{O}\cap\binom{B_i}{6}|.
\end{equation*}
Thus $\lambda|\PSL(2,q)_B|/|\PSL(2,q)_S|$ is an integer.

Since $q+1\geq8$ an involution in $\PSL(2,q)$ has at least three orbits of length $2$, and an element of order $3$ in $\PSL(2,q)$ has at least two orbits of length $3$.
Taking the union of the selected orbits in each case gives a six-point set stabilized by the corresponding element.
Hence we have $2\mid\lambda|\PSL(2,q)_B|$ and $3\mid\lambda|\PSL(2,q)_B|$.
Thus, $6\mid \lambda|\PSL(2,q)_B|$.
	
Moreover, if $q\equiv1\pmod4$, there exists an $i\in\mathbb{F}_q$ with $i^2=-1$.
Note that the set $\{0,\infty,1,-1,i,-i\}$ is stabilized by the Klein four group which is generated by $x\mapsto-x$ and $x\mapsto1/x$.
Both of them have matrix determinant $-1$, which is a square, so both lie in $T$.
Hence $4\mid\lambda|\PSL(2,q)_B|$, then $12\mid\lambda|\PSL(2,q)_B|$.
If $q\equiv1\pmod8$, then $i$ is also a square.
The transformations $x\mapsto ix$ and $x\mapsto1/x$ generate a dihedral group of order $8$ in $T$, still stabilizing $\{0,\infty,1,-1,i,-i\}$.
Hence $8\mid \lambda|\PSL(2,q)_B|$.
Therefore, $24\mid \lambda|\PSL(2,q)_B|$.
\end{proof}

\begin{lemma}\label{lem:3.4}
Let $\mathcal{D}$ be a non-trivial $6$-$(v,k,\lambda)$ design.
If $G\leq\Aut(\mathcal{D})$ acts block-transitively on $\mathcal{D}$ with $\PSL(2,q)\unlhd G\leq\PGaL(2,q)$, then
$o(\PSL(2,q),\mathcal{B})\mid\delta\gcd(e,\gamma\lambda)$.
\end{lemma}

\begin{proof}
Let  $\sigma: \GF(p^e)\rightarrow\GF(p^e), x\mapsto x^p$ be the Frobenius automorphism, and let $K=G\cap\langle\sigma\rangle$.
Since $K\cap \PSL(2,q)=1$, $K$ is isomorphic to its image in $A=G/\PSL(2,q)$.
Clearly, its image $\bar{K}\subseteq C_e\cap A$.
On the other hand, if there is a pure field element in $A$, its representative can be written as $g\sigma^a\in G$, where $g\in\PSL(2,q)$.
So $A \cap C_e\subseteq\bar{K}$.
Hence $K \cong \bar{K} = A \cap C_e$
Then, we have
\begin{equation*}
		[A:K]\mid\delta,\qquad |K|\mid e.
\end{equation*}
Since $A$ is abelian, all block stabilizers have the same images in $A$, which we denote by $I$.
If $J\leq K$ stabilizes a six-point set $S$ setwise, then the $\lambda$ blocks containing $S$ form a $J$-invariant set.
For each such block $B$, since the image of $G_B$ in $A$ is $I$ and $J\leq K$ is isomorphic to its image in $A$, we have $J_B\leq J\cap I$.
Then, considering the orbits of $B$ under $J$, we obtain
\begin{equation*}
	|B^J| = [J:J_B]=[J:J\cap I][J\cap I:J_B].
\end{equation*}
For each orbit, choose a representative $B_i$.
 Then, summing gives
\begin{equation*}
\lambda = \sum_{i=1}^{t}[J:J_{B_i}] = [J:J\cap I]\sum_{i=1}^{t}[J\cap I:J_{B_i}].
\end{equation*}
So
\begin{equation}\label{eq:2}
		[J:J\cap I]\mid\lambda.
\end{equation}
	
Next,  we will study the Sylow subgroups of $K$.
Let $U$ be a Sylow $\ell$-subgroup of $K$, with $|U|=\ell^u>1$ and $m=e/\ell^u$.
Then $U=\langle\sigma^m\rangle$, with fixed subfield $\mathbb{F}_{p^m}$.
Note that the number of fixed points of $U$ on projective line is $p^m+1$.
So, if $p^m\geq5$, $U$ fixes at least six points, and any six fixed points allow $U$ satisfy \eqref{eq:2}.
If $p^m<5$, then $(p,m)$ can only be $(3,1),(2,1),(2,2)$.
For $\ell=2,3,5$, we can still construct a six-point set stabilized by $U$:
\begin{enumerate}
		\item If $\ell=3$, since $3 \mid e$, subfield $\mathbb{F}_{p^3}$ exists.
		We can take two three-point $\sigma$-orbits in $\mathbb{F}_{p^3}\setminus\mathbb{F}_p$ and $\sigma^m$ also stabilizes these orbits. In the smallest case $p=2$, there are also exactly two such orbits.
		\item If $\ell=5$, take one five-point orbit in $\mathbb{F}_{p^5}\setminus\mathbb{F}_p$, together with $\infty$.
		\item If $\ell=2$ and $p=3$, take all six points of $\mathbb{F}_9\setminus\mathbb{F}_3$.
		\item If $\ell=2$ and $p=2$, take one four-point $\sigma$-orbit in $\mathbb{F}_{16}$, together with the two-point orbit $\mathbb{F}_4\setminus\mathbb{F}_2$. This set is stabilized by both $\sigma$ and $\sigma^2$.
\end{enumerate}
Thus $[U:U\cap I]\mid\lambda$ also holds in these four cases.
For $\ell\geq7$ and $2\leq p^m<5$, which corresponding exactly to \eqref{eq:1}.
There does not exist a six-point set stabilized by $U$.
Choose the unique subgroup $J =\langle\sigma^{m\ell}\rangle$ of index $\ell$ in $U$, which fixes $\mathbb{F}_{p^{m\ell}}$.
And $\mathbb{F}_{p^{m\ell}}$ has at least five elements.
So $J$  satisfies \eqref{eq:2}.
Since $U$ is cyclic, all of its proper subgroups are contained in the $J$.
If $U\leq I$, then $[U:U\cap I]= 1\mid \lambda$ satisfy condition \eqref{eq:2}.
If $U\nleq I$, $U\cap I$ is a subgroup of $J$, so
\begin{equation*}
[U:U\cap I] = [U:J][J:U\cap I] = \ell[J:J\cap I].
\end{equation*}
Together with $[J:J\cap I]\mid \lambda$, we have $[U:U\cap I]\mid \ell\lambda$.		
Note that the index $[K:K\cap I]$ in the cyclic group $K$ is the product of index of its Sylow subgroups.
According to above analysis, we obtain that $[K:K\cap I]$ divides $\gamma\lambda$ and since it also divides $|K|$ and $e$.
Hence
\begin{equation*}
	[K:K\cap I]\mid\gcd(e,\gamma\lambda).
\end{equation*}
Then, by $o(\PSL(2,q),\mathcal{B})=[A:I]=[A:KI]\,[K:K\cap I]$ and $[A:KI]\mid\delta$,
we get $o(\PSL(2,q),\mathcal{B})\mid\delta\gcd(e,\gamma\lambda)$.
\end{proof}

\subsection{$\lambda$ is the power of odd prime}

In this subsection, we  prove the case of Theorem \ref{th:3.1} in which $\lambda$ is a power of an odd prime.
We begin with some parameter constraints lemmas.

\begin{lemma}\label{lem:3.5}
	Suppose that $\lambda$ is odd, and let \(j\) denote the number of involutions in $\PSL(2,q)_B$.
	Then $j>0$, and
	\begin{equation*}
		q<\frac{11}{10}\frac{\delta\lambda j^2o(\PSL(2,q),\mathcal{B})}{|\PSL(2,q)_B|}
		<\frac{33}{5}\lambda o(\PSL(2,q),\mathcal{B})^2.
	\end{equation*}
Moreover, if $\lambda\leq k$, then
	\begin{equation*}
		k^5<\frac{100}{99}\frac{\delta |\PSL(2,q)_B|}{o(\PSL(2,q),\mathcal{B})}q^3.
	\end{equation*}
\end{lemma}

\begin{proof}
	
	Take an involution $g\in \PSL(2,q)$.
According to \cite{Guralnick} and \cite{Garion},  in even characteristic, an involution is unipotent and its unique fixed point can be moved to $\infty$ and $|C_{\PSL(2,q)}(g)| = q$.
In odd characteristic, an involution is semisimple and lies in a torus of the uniquely determined split or nonsplit type, according as $-1$ is a square or a nonsquare, corresponds to $q\equiv 1(\mod~4)$ and $q\equiv 3(\mod~4)$, respectively.
And	its centralizer has order $q-1$ or $q+1$, respectively.
	
As the block stabilizers are conjugate under $G$, the $\PSL(2,q)$-stabilizer of every block contains the same number of involutions, denoted by $j$.
Since the involutions in $\PSL(2,q)$ form a single conjugacy class by  \cite{Guralnick}, double-counting the elements of
\begin{equation*}
\{(g,B)| g\in T~ \text{is an involution}, B\in \mathcal{B}, B^g = B\}
\end{equation*}
yields that the number of blocks fixed by $g$ is
\begin{equation*}
		|\Fix_{\mathcal{B}}(g)|=\frac{o(\PSL(2,q),\mathcal{B})|C_{\PSL(2,q)}(g)|j}{|\PSL(2,q)_B|}.
\end{equation*}
	If $g$ stabilizes a six-point set $S$, then the orbit lengths of $g$ acting on the set of $\lambda$ blocks containing $S$ are 1 or 2.
	Since $\lambda$ is odd, at least one of blocks is fixed by $g$.
	That is to say any six-points set stabilized by $g$ is contained by at least one of the blocks is fixed by $g$, so  $|\Fix_{\mathcal{B}}(g)|>0$ and $j>0$.
	
	If $q$ is even, note that $g$ fixes one point and has $\frac{q}{2}$ two-point orbits, and that $|C_{\PSL(2,q)}(g)|=q$.
	An $g$-invariant six-point set cannot contain the unique fixed point, so the number of such sets is
\begin{equation*}
	\binom{q/2}{3}=\frac{q(q-2)(q-4)}{48}.
\end{equation*}
If $q\equiv1\pmod4$, the involution $g$ fixes two points and has $\frac{q-1}{2}$ two-point orbits, and $|C_{\PSL(2,q)}(g)|=q-1$.
	The number of $g$-invariant six-point sets is
\begin{equation*}
	\binom{(q-1)/2}{3}+\binom{(q-1)/2}{2}
	=\frac{(q+1)(q-1)(q-3)}{48}.
\end{equation*}
	If $q\equiv3\pmod4$, the involution $g$ has no fixed points, and that $|C_{\PSL(2,q)}(g)|=q+1$.
The number of $g$-invariant six-point sets is also
\begin{equation*}
	\binom{(q+1)/2}{3}=\frac{(q+1)(q-1)(q-3)}{48}.
\end{equation*}
	In the last case, if $k$ were odd, there would be no $g$-fixed block, contradicting $|\Fix_{\mathcal{B}}(g)|>0$.
Hence $k$ must be even in this case.
	
	Through a similar analysis, we obtain that the number of $g$-invariant six-point sets contained in a $g$-fixed block is $D/48$, where
\begin{equation*}
	D=\begin{cases}
		k(k-2)(k-4),&k\text{ even},\\
		(k-1)(k-3)(k-5),&k\text{ odd}.
	\end{cases}
\end{equation*}
	
And the same six-point set can be covered by more than one fixed block, so we have $N_g\leq |\Fix_{\mathcal{B}}(g)|\frac{D}{48}$, where $N_g$ is the total number of $g$-invariant six-point sets.
Then, we get
	\begin{equation}\label{eq:3}
		\frac{o(\PSL(2,q),\mathcal{B})jD}{|\PSL(2,q)_B|}\geq E,\qquad
		E=\begin{cases}
			(q-2)(q-4),&q\text{ even},\\
			(q-1)(q-3),&q\text{ odd}.
		\end{cases}
	\end{equation}
By (A) of Lemma \ref{lem:3.2}, we have $k\geq10001$.
Then for even $k$, we have
\begin{equation*}
	\frac{D^2}{(k)_6}
	=\frac{k}{k-1}\frac{k-2}{k-3}\frac{k-4}{k-5}
	<\left(\frac{1000}{999}\right)^3<\frac{101}{100}.
\end{equation*}
For odd $k$ we also have
\begin{equation*}
\frac{D^2}{(k)_6}< 1 < \frac{101}{100}.
\end{equation*}
Squaring \eqref{eq:3} and substituting Lemma~\ref{lem:3.2}(B), we obtain
\begin{equation*}
	\frac{E^2}{(q-2)_3}<\frac{101}{100}\frac{o(\PSL(2,q),\mathcal{B})\delta\lambda j^2}{|\PSL(2,q)_B|}.
\end{equation*}
	For even $q$, the left is $q-3-1/(q-3)>q-4>(100/101)q$.
And for odd $q$ it is $\frac{(q-1)^2(q-3)}{(q-2)(q-4)}>q$,
then the inequality $q<\frac{11}{10}\frac{\delta\lambda j^2o(\PSL(2,q),\mathcal{B})}{|\PSL(2,q)_B|}$ holds because \(q^2-q-3>0\).
Moreover, since $j<|\PSL(2,q)_B|$ and $\delta |\PSL(2,q)_B|<6~o(\PSL(2,q),\mathcal{B})$, we have
\begin{equation*}
	\frac{11}{10}\frac{\delta\lambda j^2o(\PSL(2,q),\mathcal{B})}{|\PSL(2,q)_B|}
	<\frac{11}{10}\delta\lambda |\PSL(2,q)_B|o(\PSL(2,q),\mathcal{B})
	<\frac{33}{5}\lambda o(\PSL(2,q),\mathcal{B})^2.
\end{equation*}
	Finally, as $(k)_6>(99/100)k^6$ when $k\geq 10001$, together with $(q-2)_3<q^3$, $(k)_6 =(q-2)_3\delta\lambda|\PSL(2,q)_B|/o(\PSL(2,q),\mathcal{B})$ and $\lambda\leq k$, we get
\begin{equation*}
		k^5<\frac{100}{99}\frac{\delta |\PSL(2,q)_B|}{o(\PSL(2,q),\mathcal{B})}q^3.
\end{equation*}
\end{proof}

\begin{corollary}\label{cor:3.6}
Let $j$ be the number of involutions in $\PSL(2,q)_B$, we obtain
	\begin{enumerate}[{\rm(i)}]		
		\item if $q$ is odd and $2\mid |\PSL(2,q)_B|$, then $\frac{j}{|\PSL(2,q)_B|}\leq\frac{3}{4}$;
		
		\item if $6\mid |\PSL(2,q)_B|$, then $\frac{j}{|\PSL(2,q)_B|}\leq \frac{1}{2}$ for even $q$ and $\frac{j}{|\PSL(2,q)_B|}\leq \frac{7}{12}$ for odd $q$.
	\end{enumerate}
	  In particular, if $\lambda$ is odd and $6\mid|\PSL(2,q)_B|$, then
	\[
	q<\frac{33}{20}\lambda o(T,\mathcal{B})^2\quad(p=2),\qquad
	q<\frac94\lambda o(T,\mathcal{B})^2\quad(p\text{ an odd prime}).
	\]
\end{corollary}
\begin{proof}
	We analyzed each case according to Dickson's classification of subgroups of $\PSL(2,q)$\cite{Dickson}.
	A cyclic group has at most one involution.
	And in $A_4,S_4,A_5$ the proportions are $\frac{1}{4}$, $\frac{3}{8}$, $\frac{1}{4}$, respectively.
	
	A dihedral group of order $2n$ has $n$ involutions if $n$ is odd and $n+1$ if $n$ is even.
	In even characteristic the tori have odd order, so $n$ is odd.
	In odd characteristic the proportion of involutions is at most $\frac{3}{4}$, and at most $\frac{7}{12}$ when $6\mid |\PSL(2,q)_B|$.
	
	For $E_{p^u}:C_c$ in even characteristic, the involutions are precisely the nonidentity translations.
	If $6\mid |\PSL(2,q)|_B$, the complement $C_c$ has order at least three, so the proportion is less than $\frac{1}{3}$.
	In odd characteristic, if $C_c$ has even order, then it has order at least two, giving the proportion is less than $\frac{1}{2}$.
	If $C_c$ has odd order, there are no involutions.
	
	All involutions in \(\operatorname{PSL}(2,q)\) form a conjugacy class.
	Then, the proportion of involutions in $\PSL(2,q)$ is $\frac{1}{q}$ for even $q$ and $1/(q-(-1)^{(q-1)/2})$ for odd $q$.
	In $\PGL(2,q)$ for odd $q$, the two classes of involutions give a total proportion of $q/(q^2-1)$~\cite{Guralnick}.
	Consequently, the upper bound of $\frac{j}{|\PSL(2,q)_B|}$ is attained in the dihedral group case.
	Then, substitution in Lemma \ref{lem:3.5} gives the bounds on $q$.
\end{proof}

%
%

\begin{lemma}\label{lem:3.7}
Suppose that $\lambda=a^m$, where $a$ is an odd prime and $m\geq1$ is an integer.
Then	
\begin{enumerate}[{\rm(i)}]	
\item If $a=5$, then $\lambda\leq5ka^{\nu_a(o(\PSL(2,q),\mathcal{B}))}$;

\item If $a\neq5$, $\lambda\leq ka^{\nu_a(o(\PSL(2,q),\mathcal{B}))}$.
\end{enumerate}
Moreover, if $\gamma=1$, then $a^{\nu_a(o(\PSL(2,q),\mathcal{B}))}>1$ and $a^{\nu_a(o(\PSL(2,q),\mathcal{B}))}\mid e$.
\end{lemma}
\begin{proof}
Since $a\nmid\delta$ and $\lambda$ is a power of $a$, comparing the $a$-parts of both sides of the identity in Lemma~\ref{lem:3.2}(B) gives
\begin{equation}\label{eq:4}
		\lambda=a^{\nu_a(o(\PSL(2,q),\mathcal{B}))}\,\frac{a^{\nu_a((k)_6)}}{a^{\nu_a(|\PSL(2,q)_B|(q-2)_3)}}.
\end{equation}
For $a=3$, exactly two of $k,k-1,\ldots,k-5$ are multiples of three.
Hence $3^{\nu_3((k)_6)}\leq3k$.
On the other hand, $3\mid (q-2)_3$ so $\lambda\leq a^{\nu_a(o(\PSL(2,q),\mathcal{B}))}k$.
For $a=5$, at most two of the six integers are multiples of five. 
If there are two, they differ by five, so $5^{\nu_5((k)_6)}\leq5k$. 
Thus $\lambda\leq5a^{k\nu_a(o(\PSL(2,q),\mathcal{B}))}$.
For $a\geq7$, at most one of the six integers is divisible by $a$, so $a^{\nu_a((k)_6)}\leq k$.
Thus $\lambda\leq ka^{\nu_a(o(\PSL(2,q),\mathcal{B}))}$.
	
Suppose that \(\gamma=1\). 
By Lemma~\ref{lem:3.4}, we have $\frac{o(\PSL(2,q),\mathcal{B})}{a^{\nu_a(o(\PSL(2,q),\mathcal{B}))}}\mid\delta$ and  $a^{\nu_a(o(\PSL(2,q),\mathcal{B}))}\mid e$.
If $a^{\nu_a(o(\PSL(2,q),\mathcal{B}))}=1$, then $o(\PSL(2,q),\mathcal{B})\leq\delta$, moreover $|\PSL(2,q)|<6$.
For $a\ne3$, as $6\mid |\PSL(2,q)_B|\lambda$, we get that $6<|\PSL(2,q)_B|$, a contradiction.
For $a=3$, we have $\lambda\leq k$.
Lemma~\ref{lem:3.5} and $o(\PSL(2,q),\mathcal{B})\leq\delta\leq2$ yield $q<(132/5)k<27k$ and $k^5<(200/33)q^3<7q^3$.
Hence $q^2<7\cdot27^5<20001^2$, This contradicts Lemma~\ref{lem:3.2} A.
Thus $a^{\nu_a(o(\PSL(2,q),\mathcal{B}))}>1$.
\end{proof}

\begin{lemma}\label{lem:3.8}
Suppose that $\lambda=a^m$, where $a$ is an odd prime and $m\geq1$ is an integer, we can get the bound on $q$ in terms of $a^{\nu_a(o(\PSL(2,q),\mathcal{B}))}$, which are listed in Table \ref{tab:1}.
Moreover, $a^{\nu_a(o(\PSL(2,q),\mathcal{B}))}\in\{3,9,27\}$ for $a=3$ and $a^{\nu_a(o(\PSL(2,q),\mathcal{B}))}\in\{5,25\}$ for $a=5$.
\end{lemma}
\begin{table}[htbp]
	\centering
	\caption{Bounds on $q$ in terms of $a^{\nu_a(o(\PSL(2,q),\mathcal{B}))}$}
	\label{tab:1}
	\begin{tabular}{c|cc}
		\toprule
		& $p=2$ & $p$ odd \\
		\hline
		$a=3$ & $q<276\big[a^{\nu_a(o(\PSL(2,q),\mathcal{B}))}\big]^8$ & $q<2100\big[a^{\nu_a(o(\PSL(2,q),\mathcal{B}))}\big]^8$ \\
		$a=5$ & $q<1100\big[a^{\nu_a(o(\PSL(2,q),\mathcal{B}))}\big]^8$ & $q<75000\big[a^{\nu_a(o(\PSL(2,q),\mathcal{B}))}\big]^8$ \\
		$a\ge7$ & $q<9\big[a^{\nu_a(o(\PSL(2,q),\mathcal{B}))}\big]^8$ & $q<600\big[a^{\nu_a(o(\PSL(2,q),\mathcal{B}))}\big]^8$ \\
		\bottomrule
	\end{tabular}
\end{table}

\begin{proof}
On one hand, we estimate the upper bound of $(k)_6$ and get $k^6<\frac{100}{99}\frac{\delta |\PSL(2,q)_B|}{o(T,\mathcal{B})}\lambda q^3$.
Since $\delta |\PSL(2,q)_B|<6~o(\PSL(2,q),\mathcal{B})$, we have $k^6<(200/33)\lambda q^3$.
Then, according to Lemma~\ref{lem:3.7}, we get that
\begin{equation*}
	k^5<\frac{200}{33}a^{\nu_a(o(\PSL(2,q),\mathcal{B}))}q^3\quad(a\ne5),\qquad
	k^5<\frac{1000}{33}a^{\nu_a(o(\PSL(2,q),\mathcal{B}))}q^3\quad(a=5).
\end{equation*}
On the other hand, by Lemma \ref{lem:3.5}, we have $q<\frac{33}{5}(\frac{j}{|\PSL(2,q)_B|})^2\lambda o(T,\mathcal{B})^2$.
Multiply it by the inequality $k^6<(200/33)\lambda q^3$, after sorting out we obtain
\begin{equation}\label{eq:5}
	q<276\left(\frac{jo(\PSL(2,q),\mathcal{B})}{|\PSL(2,q)_B|}\right)^5\left(\frac{\lambda}{k}\right)^3.
\end{equation}
If $\gamma=1$, then $\frac{o(\PSL(2,q),\mathcal{B})}{a^{\nu_a(o(\PSL(2,q),\mathcal{B}))}}\mid\delta$.
So $o(\PSL(2,q),\mathcal{B})=a^{\nu_a(o(\PSL(2,q),\mathcal{B}))}$ in even characteristic and $o(\PSL(2,q),\mathcal{B})\in\{a^{\nu_a(o(\PSL(2,q),\mathcal{B}))},2a^{\nu_a(o(\PSL(2,q),\mathcal{B}))}\}$ in odd characteristic.
Then substituting the upper bounds of $\frac{j}{|\PSL(2,q)_B|}$ and $\lambda$ from Corollary \ref{cor:3.6} and Lemma \ref{lem:3.7} into the above inequality to obtain Table \ref{tab:1}.
Then $a^{\nu_a(o(\PSL(2,q),\mathcal{B}))}\mid e$ together with the Table 1 give
\begin{equation*}
2^{a^{\nu_a(o(\PSL(2,q),\mathcal{B}))}}\leq q<75000[a^{\nu_a(o(\PSL(2,q),\mathcal{B}))}]^8.
\end{equation*}
For this inequality to hold, we must have $1<a^{\nu_a(o(\PSL(2,q),\mathcal{B}))}<81$.
In particular, for $a=3$, we have $a^{\nu_a(o(\PSL(2,q),\mathcal{B}))}\in\{3,9,27\}$;
and for $a=5$, we have $a^{\nu_a(o(\PSL(2,q),\mathcal{B}))}\in\{5,25\}$.
\end{proof}

\begin{lemma}\label{lem:3.9}
Suppose that $\gamma=\ell\geq7$ and that $\lambda$ is odd.
If $6$ divides $|\PSL(2,q)_B|$, $o(\PSL(2,q),\mathcal{B})\mid\delta\ell$, and $\lambda\leq k$, then no such design exists.
\end{lemma}
\begin{proof}
According to Lemma \ref{lem:3.2} (D), we have $\delta |\PSL(2,q)_B|<6o(\PSL(2,q),\mathcal{B})$.
Together with condition  $6\mid |\PSL(2,q)_B|$, we obtain $o(\PSL(2,q),\mathcal{B})>\delta$.
Since $o(\PSL(2,q),\mathcal{B})\mid\delta\ell$, this forces $o(\PSL(2,q),\mathcal{B})=\ell$ in characteristic two, and $o(\PSL(2,q),\mathcal{B})=\ell$ or $2\ell$ in characteristic three.
In particular, $|\PSL(2,q)_B|<6\ell$.
	
Firstly, in characteristic two, we employ Dickson’s classification \cite{Dickson} of subgroups of $\operatorname{PSL}(2,q)$. Neither a $2$-group nor a cyclic subgroup of an odd-order torus satisfies $6\mid |\PSL(2,q)_B|$.
Since $\PSL(2,q)$ has no element of order four, $\PSL(2,q)_B$ cannot be $S_4$.
If $\PSL(2,q)_B$ is a dihedral subgroup of order divisible by $6$, then its rotation subgroup lies in the torus of order $q+1$ when $e$ is odd, and in the torus of order $q-1$ when $e$ is even.
Since $e=\ell^s$ or $2\ell^s$ and $3\nmid\ell$, we get that $\nu_3(|D_{2n}|) = 1$.
Every other prime divisor $d$ of that order satisfies $\ell\mid\operatorname{ord}_d(4)$, so $\ell\mid d-1$.
Then $n\geq 3d>3\ell$, contradicting $n<3\ell$.
Thus the only possibility in the dihedral case is $\PSL(2,q)_B\cong S_3$.
If $\PSL(2,q)_B\cong E_{2^u}:C_c$, where $c\mid p^u-1$ and $c\mid 2^e-1$, we have $c\mid 2^{\gcd(u,e)}-1$.
And $3\mid c$ forces $e$ to be even, and $2^u<2\ell$ gives $u<\ell$.
So $c=3$ and $u$ is even.
Thus $\PSL(2,q)_B=E_{2^u}:C_3$ with $u$ even.
And this case includes $A_4$.
If $\PSL(2,q)_B$ is a subfield group, note that the subfield groups of degrees one and two are $S_3$ and $A_5$, respectively.
Every other possible subfield degree is at least $\ell$ and gives a group whose order exceeds the bound $6\ell$.
And $A_5$ requires $e$ to be even and $\ell\geq11$.
	
Next, in characteristic three, analogously, the dihedral group and Borel subgroup and their subgroups cannot satisfy $6\mid |\PSL(2,q)_B|$.
Note that, in this case, $q\equiv3\pmod8$ and $q\equiv\pm2\pmod5$ hold, which exclude $S_4$ and $A_5$, respectively.
The only subfield group within the order bound is $\PSL(2,3)=A_4$, which is the sole remaining possibility.
	
Substituting the their values of $(|\PSL(2,q)_B|,j)$ into Lemma \ref{lem:3.5} gives the following table:
\begin{center}
		\begin{tabular}{@{}lccc@{}}
			\toprule
			$H$ & $(|\PSL(2,q)_B|,j)$ & Upper bound for $q$ & Upper bound for $k^5$\\
			\midrule
			$S_3$ & $(6,3)$ & $2k\ell$ & $7q^3/\ell$\\
			$A_4$ in characteristic three & $(12,3)$ & $4k\ell$ & $25q^3/\ell$\\
			$E_{2^u}:C_3$ ($u$ is even) & $(3\cdot2^u,2^u-1)$ & $11\cdot2^uk\ell /30$ & $31\cdot2^uq^3/(10\ell)$\\
			$A_5$ & $(60,15)$ & $5k\ell$ & $61q^3/\ell$\\
			\bottomrule
		\end{tabular}
\end{center}
Eliminating $k$ in the first two rows gives $2^\ell<q<16\ell^2$ and $3^\ell<q<160\ell^2$, respectively.
For $\ell\geq11$ we have $2^\ell>16\ell^2$ and $3^\ell>160\ell^2$, a contradiction.
Suppose that $\ell=7$ and $e$ is odd. 
If $e=7$, we have $q<20001$, a contradiction to Lemma \ref{lem:3.2} (A).
If $e\geq49$,  then we obtain $q>16\ell^2$ and $q>160\ell^2$, a contradiction.
In the $S_3$ case with $e$ even, we have $2^{2\ell}>16\ell^2$ for all $\ell\geq7$.
In the third row, $2^u<2\ell$ gives
\begin{equation*}
	q^2<\frac{31}{10}\left(\frac{11}{30}\right)^5\ell^42^{6u}<4\ell^{10}.
\end{equation*}
If $\ell\geq11$, we have $q<2\ell^5<2^{2\ell}$, which contradicts $q=2^{2\ell}$.
If $\ell=7$, then $2^u=4$.
Then, by Lemma \ref{lem:3.5}, we have $q<(33/40)k\ell<k\ell$.
Furthermore, using Lemma \ref{lem:3.5} again, we obtain  $k^5<13q^3/\ell$.
Hence $q<4\ell^2<2^{2\ell}=q$, a contradiction.
Similarly, the last row yields $q<500\ell^2<2^{2\ell}$ for $\ell\geq11$, a contradiction.
Therefore, the conclusion follows.
\end{proof}

Now, we complete the proof of Theorem \ref{th:3.1} in the case $\lambda$ is a power of an odd prime by establishing three propositions.

\begin{proposition}\label{pro:3}
Let $\PSL(2,q)\unlhd G\leq\PGaL(2,q)$.
There is no non-trivial $G$-block-transitive $6$-$(v,k,\lambda)$ designs with $\lambda$ is the power of $3$.
\end{proposition}
\begin{proof}
	Suppose that $\lambda=3^m$.
By Lemmas~\ref{lem:3.3} and~\ref{lem:3.7}, we have $2\mid |\PSL(2,q)_B|$ and $\lambda\leq 3^{\nu_3(o(\PSL(2,q),\mathcal{B}))}k$.

We now divide the proof into two cases, depending on the value of $\gamma$, and treat each case separately.
	
\textbf{Case 1}: $\gamma=1$.
	
By Lemma \ref{lem:3.8}, we have $3^{\nu_3(o(\PSL(2,q),\mathcal{B}))}=3,9$ or $27$.
For $3^{\nu_3(o(\PSL(2,q),\mathcal{B}))} = 3$, from Table \ref{tab:1}, we obtain that $2^e =q<276\cdot 3^8$ for $p = 2$ and $3^e <q <22100\cdot 3^8$ for odd $p$.
Since $3^{\nu_3(o(\PSL(2,q),\mathcal{B}))}\mid e$, the only possible values of $e$ are  $\{3,6,9,12\}$.
The cases $3^{\nu_3(o(\PSL(2,q),\mathcal{B}))}=9$ and $3^{\nu_3(o(\PSL(2,q),\mathcal{B}))}=27$ are handled in the same way.
In summary, $e$ can take values only in $\{3,6,9,12,15,18,27\}$.

If $e = 6$, by Lemma \ref{lem:3.8}, we have
\begin{equation*}
(\frac{33k^5}{200\cdot3^{\nu_3(o(\PSL(2,q),\mathcal{B}))}})^{\frac{1}{3}}<p^6<2100[3^{\nu_3(o(\PSL(2,q),\mathcal{B}))}]^8,
\end{equation*}
where $3^{\nu_3(o(\PSL(2,q),\mathcal{B}))}$ is the maximum value in this situation.
Thus, for $e = 6$, $p = 11,13$ .
Applying the same argument to the remaining candidate values of $e$ yields the results summarized in Table \ref{tab:2}.
\begin{table}[ht!]
	\centering
	\caption{Values of $e$ and the corresponding primes $p$}
	\label{tab:2}
	\begin{tabular}{c|l}
		\toprule
		$e$ & $p$ \\
		\hline
		3 & primes $p\geq 29$ \\
		6 & $11,13$ \\
		9 & $5,7,11,13$ \\
		18 & $3$ \\
		27 & $2,3$ \\
		\bottomrule
	\end{tabular}
\end{table}

First consider the case \(e=3\). 
Here $3^{\nu_3(o(\PSL(2,q),\mathcal{B}))}=3$ and $o(\PSL(2,q),\mathcal{B})=3$ or $6$.
Since $|\PSL(2,q)_B|$ is even and $|\PSL(2,q)_B|<3o(\PSL(2,q),\mathcal{B})$, we have $|\PSL(2,q)_B|\leq16$.
Since $p\ge29$ and $|\PSL(2,q)_B|\le16$, Dickson’s classification \cite{Dickson} shows that $\PSL(2,q)_B$ is cyclic, dihedral, or isomorphic to $A_4$.
Then, according to Corollary \ref{cor:3.6}, we obtain $\frac{j^2}{|\PSL(2,q)_B|}\leq\frac{81}{16}$.
Then, by Lemma \ref{lem:3.5}, we have $q<201k$, and $k^5<17q^3$.
By Lemma \ref{lem:3.2} (A), we have $k\geq10001$.
Then $1800000<q<2400000$.
The only prime cubes in this interval are $127^3$ and $131^3$.
For the remaining rows of Table 2, we can determine all possible values of $q$ by a similar analysis (see the first column of Table \ref{tab:3}).

Note that for any $q$, if there exist two integer $d_1$ and $d_2$ such that  $\gcd(d_i, o(\PSL(2,q),\mathcal{B}))=1$ and $d_i \mid (q-2)_3$.
By Lemma \ref{lem:3.2} (B), we have  $d_i$ divides $(k)_6$, $i\in\{1,2\}$.
And by Lemma \ref{lem:3.5} and $a^{\nu_a(o(\PSL(2,q),\mathcal{B}))}\leq3^{\nu_3(e)}$ we get the upper bound on $k$.
Furthermore, if $d_i>k$ holds, then it contradicts $d_i\mid(k)_6$.
If $d_i\leq k$, $i\in{1,2}$, then one of $k-5,\ldots,k$ is a multiple of $d_i$.
Let $u_i$ be a multiple of $d_i$, then the following conditions must hold
\begin{equation*}
 \min|u_1-u_2|\leq5.
\end{equation*}
Applying the above steps to each of the 11 cases for $q$ yields Table \ref{tab:3}.
\begin{table}\small
\center
\caption{Closest multiples in ordinary field for $a = 3$}
\label{tab:3}
	\begin{tabular}{@{}rrrrrr@{}}
		\toprule
		$q$ & Upper bound on $k$ & $d_1$ & $d_2$ & Closest pair $(u_1,u_2)$ & $\min|u_1-u_2|$\\ \midrule
		$127^3$ & $11000$ & $1193$ & $101$ & $(5965,5959)$ & $6$\\
		$131^3$ & $11600$ & $1051$ & $151$ & $(1051,1057)$ & $6$\\
		$11^6$ & $10100$ & $3529$ & $251$ & $(3529,3514)$ & $15$\\
		$13^6$ & $18300$ & $51349$ & -- & -- & --\\
		$5^9$ & $14000$ & $997$ & $653$ & $(1994,1959)$ & $35$\\
		$7^9$ & $82000$ & $121547$ & -- & -- & --\\
		$11^9$ & $940000$ & $31177$ & $1427$ & $(405301,405268)$ & $33$\\
		$13^9$ & $2310000$ & $11197993$ & -- & -- & --\\
		$3^{18}$ & $317000$ & $4657$ & $1871$ & $(209565,209552)$ & $13$\\
		$2^{27}$ & $210000$ & $2731$ & $1801$ & $(84661,84647)$ & $14$\\
		$3^{27}$ & $149000000$ & $797161$ & $2693$ & $(129937243,129937250)$ & $7$\\
		\bottomrule
	\end{tabular}
\end{table}

As shown in this table, either $d_1>k$ or the difference between the multiples of $d_1$ and $d_2$ exceeds $5$.
Hence none of these cases are valid.
	
\textbf{Case 2}: $\gamma=\ell$.
	
In this case, we have $o(\PSL(2,q),\mathcal{B})\mid\delta\ell$, $3^{\nu_a(o(\PSL(2,q),\mathcal{B}))}=1$ and $\lambda\leq k$.
If $3\mid |\PSL(2,q)_B|$, then $6\mid |\PSL(2,q)_B|$, since the stabilizer has even order. 
This case is ruled out by Lemma~\ref{lem:3.9}.
Now, we assume that $3\nmid |\PSL(2,q)_B|$.
Substituting $\frac{j}{|\PSL(2,q)_B|}<1$ in even characteristic and $\frac{j}{|\PSL(2,q)_B|}\leq\frac{3}{4}$ in odd characteristic into \eqref{eq:5} gives
\begin{equation*}
		q<276\ell^5\quad(p=2),\qquad q<2100\ell^5\quad(p=3).
\end{equation*}
If $s\geq2$, then $q\geq2^{\ell^2}>2100\ell^5$ for all $\ell=7$.
Hence $s=1$.
If $q=3^\ell$, we have $\ell=17$ or $19$;
if $q=2^\ell$, we have $\ell=23,29$ or $31$;
and if $q=2^{2\ell}$, we have $\ell=11$ or $13$.
	
Next, let $k-i$ ($i\in{0,\dots,5}$) be a term of maximal $3$-adic valuation among $k,k-1,\ldots,k-5$.
And there are exactly two of these six numbers that are multiples of $3$.
So, the other multiple of three provides exactly one factor of three, and $3\nmid o(\PSL(2,q),\mathcal(B))|\PSL(2,q)_B|$.
Thus, by \eqref{eq:4}, we have
\begin{equation*}
	\nu_3(k-i)=m+\nu_3((q-2)_3)-1.
\end{equation*}
On one hand, by Lemma \ref{lem:3.5} and Lemma \ref{lem:3.7}, we obtain $k^5<(\frac{200}{33})q^3$ and $\frac{5q}{33(\delta\ell)^2}<3^m\leq k$.
These inequalities restrict the possible values of $m$, which in turn restricts the possible values of $k-i$.
On the other hand, note that for any $q$, if there exists $d$ such that $d \mid (q-2)_3$ and $\gcd(d, o(\PSL(2,q),\mathcal{B}))=1$.
Since Lemma \ref{lem:3.2} (B), we have  $d$ divides $(k)_6$, so interval $[k-i-5,k-i+5]$ must contain a multiple of $d$.
Thus, Let $u$ be a multiple of $d$ among these six numbers, the following conditions must hold:
\begin{equation*}
	k-5\leq u\leq k,\qquad \min|u-(k-i)|\leq 5.
\end{equation*}
	
Similarly, applying the above steps to each of the 7 cases for $q$ yields Table \ref{tab:4}.
\begin{table}\small
    \center
    \caption{Closest multiples in the exceptional field for $a = 3$}
    \label{tab:4}
		\begin{tabular}{@{}r r c l r r@{}}
			\toprule
			$q$ & Upper bound on $k$ & $m$ & Possible $k-i$ & $d$ &  $\min|u-(k-i)|$\\ \midrule
			$2^{2\cdot11}$ & $13500$ & $8$ & $13122$ & $31$ & $9$\\
			$2^{23}$ & $20500$ & $8,9$ & $13122,19683$ & $337$ & $21$\\
			$2^{2\cdot13}$ & $72000$ & -- & -- & -- & --\\
			$2^{29}$ & $250000$ & $11$ & $177147$ & $73$ & $24$\\
			$2^{31}$ & $570000$ & $12$ & -- & -- & --\\
			$3^{17}$ & $106000$ & $9,10$ & $19683,2\cdot19683,\ldots,5\cdot19683$ & $1429$ & $137$\\
			$3^{19}$ & $395000$ & $11$ & $177147,354294$ & $37$ & $9$\\ \bottomrule
		\end{tabular}
\end{table}
As shown in the table above, either there are no $m$ and $k-i$ satisfying the conditions, or the difference between the multiples of $d$ and $k_i$ exceeds $5$.
Hence none of these cases are valid.
\end{proof}

\begin{proposition}\label{pro:5}
Let $\PSL(2,q)\unlhd G\leq \PGaL(2,q)$.
There is no non-trivial $G$-block-transitive $6$-$(v,k,\lambda)$ designs with $\lambda$ is the power of $5$.
\end{proposition}
\begin{proof}
Suppose that $\lambda=5^m$. 
By Lemmas~\ref{lem:3.3} and~\ref{lem:3.7}, we obtain $6\mid |\PSL(2,q)_B|$ and $\lambda\leq5k\cdot5^{\nu_5(o(\PSL(2,q),\mathcal{B}))}$.
If $5\mid (q-2)_3$, then $\lambda\leq 5^{\nu_5(o(\PSL(2,q),\mathcal{B}))}k$.
	
We now divide the proof into two cases, depending on the value of $\gamma$, and treat each case separately.

\textbf{Case 1}: $\gamma=1$.

By Lemma \ref{lem:3.8}, we have $5^{\nu_a(o(\PSL(2,q),\mathcal{B}))}=5$ or $25$.
At first, if $5^{\nu_5(o(\PSL(2,q),\mathcal B))}=5$.
According to Table \ref{tab:1}, if $p=2$, then $2^e=q<1100\cdot5^8$.
Since $5\mid e$ and $q\geq20001$, which implies $e=15,20$ or $25$.
If $p$ is odd, then $3^e\leq q<75000\cdot5^8$.
So $e=5,10,15$ or $20$.
If $5^{\nu_5(o(\PSL(2,q),\mathcal B))}=25$, for $p=2$, we have $2^e<1100\cdot25^8$;
 and for odd $p$, we have $p^e<75000\cdot25^8$.
Since $25\mid e$, both of them give $e=25$, and moreover $p$ is exactly $3$.

Next, we analyze these possible values of $e$ one by one.
If $e=5$, by Table \ref{tab:1} and its analysis, we have $20001\leq p^5<75000\cdot5^8$, which implies $11\leq p<127$.
A similar analysis of the remaining possible values of $e$ shows that $q$ can take only finitely many values.
Furthermore,  in this case, we always have $\lambda\leq25k$.
Then substituting it into Lemma \ref{lem:3.5}, then
\begin{equation*}
		k^5<\frac{5000}{33}q^3<3^5q^3.
\end{equation*}
Since $k\geq10001$, we can rule out the cases $(p,e)=(2,5),(2,10),(2,15),(3,10),(11,5),(13,5)$.
All remaining cases are shown in Table \ref{tab:5}.
Thus, there are 19 possible values of $q$.
\begin{table}[htbp]
		\centering
		\caption{Values of $e$ and the corresponding primes $p$}
\label{tab:5}
	\begin{tabular}{c|l}
			\hline
			$e$ & $p$ \\
			\hline
			$5$  & $17,19,23,29,31,37,41,43,47,61,71,101$ \\
			$10$ & $5,11$ \\
			$15$ & $3$ \\
			$20$ & $2,3$ \\
			$25$ & $2,3$ \\
			\hline
		\end{tabular}
	\end{table}

Applying the same method used to analyze the possible values of $q$ in Proposition \ref{pro:3} to these 19 cases yields Table \ref{tab:6}.
As shown in the table above, either \(d_1>k\) or the difference between the multiples of \(d_1\) and \(d_2\) exceeds $5$.
Thus, all 19 cases can likewise be ruled out.
	\begin{table}[ht!]
		\centering
        \caption{Closest multiples in the ordinary field for $a = 5$}
		\label{tab:6}
		\small
		\begin{tabular}{@{}rrrrrr@{}}
			\toprule
			$q$ & Upper bound on $k$ & $d_1$ & $d_2$ & Closest pair $(u_1,u_2)$ & $\min|u_1-u_2|$ \\
			\midrule
			$2^{20}$  & $12288$    & $524287$   & --     & --                  & --     \\
			$2^{25}$  & $98304$    & $178481$   & --     & --                  & --     \\
			$3^{15}$  & $59049$    & $2869781$  & --     & --                  & --     \\
			$3^{20}$  & $1594323$  & $363889$   & $1597$ & $(363889,364116)$   & $227$  \\
			$3^{25}$  & $43046721$ & $43288643$ & --     & --                  & --     \\
			$5^{10}$  & $46875$    & $4882811$  & --     & --                  & --     \\
			$11^{10}$ & $5314683$  & $1439209$  & $9011$ & $(4317627,4316269)$ & $1358$ \\
			$17^5$    & $14739$    & $709927$   & --     & --                  & --     \\
			$19^5$    & $20577$    & $5527$     & $2411$ & $(16581,16877)$     & $296$  \\
			$23^5$    & $36501$    & $70729$    & --     & --                  & --     \\
			$29^5$    & $73167$    & $297263$   & --     & --                  & --     \\
			$31^5$    & $89373$    & $246803$   & --     & --                  & --     \\
			$37^5$    & $151959$   & $34671977$ & --     & --                  & --     \\
			$41^5$    & $206763$   & $669689$   & --     & --                  & --     \\
			$43^5$    & $238521$   & $585691$   & --     & --                  & --     \\
			$47^5$    & $311469$   & $1281257$  & --     & --                  & --     \\
			$61^5$    & $680943$   & $1130651$  & --     & --                  & --     \\
			$71^5$    & $1073733$  & $1209269$  & --     & --                  & --     \\
			$101^5$   & $3090903$  & $30376013$ & --     & --                  & --     \\
			\bottomrule
		\end{tabular}
	\end{table}

\textbf{Case 2}: $\gamma=\ell$.
	
Since $5\ne\ell$, by Lemma~\ref{lem:3.4}, we have $o(\PSL(2,q),\mathcal{B})$.
So $\nu_5(o(\PSL(2,q),\mathcal{B})) = 0$ and $5^{\nu_5(o(\PSL(2,q),\mathcal{B}))}=1$.
Here $q$ is $2^{\ell^s}$, $2^{2\ell^s}$ or $3^{\ell^s}$, so $5\mid (q-2)_3$ and $\lambda\leq k$.
Thus, by Lemma~\ref{lem:3.9}, none of these cases can occur.
\end{proof}

\begin{proposition}\label{pro:7}
Let $\PSL(2,q)\unlhd G\leq\PGaL(2,q)$.
There is no non-trivial $G$-block-transitive $6$-$(v,k,\lambda)$ designs with $\lambda$ is the power of $a$ and $a\geq 7$ is a prime.
\end{proposition}
\begin{proof}
Suppose that $\lambda=a^m$.
Then, by Lemma~\ref{lem:3.3}, we have $6\mid |\PSL(2,q)_B|$, and by Lemma~\ref{lem:3.7}, we have $\lambda/k\leq a^{\nu_a(o(\PSL(2,q),\mathcal{B}))}/a$.
Substituting the bounds on $j/|\PSL(2,q)_B|$ from Corollary \ref{cor:3.6} into inequality \eqref{eq:5}, we obtain taht $q<9e^8$ for $p=2$ and $q<4864e^8$ for odd $p$.
So, we have
	\begin{equation}\label{eq:large-a-field-degree}
		e\leq47\quad(p=2),\qquad e\leq33\quad(p\text{ odd}).
	\end{equation}

We now divide the proof into two cases, depending on the value of $\gamma$, and treat each case separately.
	
	\textbf{Case 1}: $\gamma=1$.
	
By Lemma \ref{lem:3.7}, we have $a^{\nu_a(o(\PSL(2,q),\mathcal{B}))}\leq e\leq 47$.
So $a^{\nu_a(o(\PSL(2,q),\mathcal{B}))} = a$.
Then, in characteristic two,  by the definition of $\gamma$ and Lemma \ref{lem:3.7}, we have $3a\leq e\leq47$, which means $a\leq 13$.
Note that, among $a=7,11$ and $13$, the conditions in Table \ref{tab:1} are satisfied only when $(a,e)=(7,21)$.
In odd characteristic, there are only finitely many cases that satisfy the conditions in Table 1; they are listed in Table \ref{tab:7}.
	
On one hand, according to Lemma \ref{lem:3.4}, we have  $\frac{o(\PSL(2,q),\mathcal{B})}{a}\mid \delta$.
Then, by Corollary \ref{cor:3.6}, we obtain that $q<(33/20)a^2\lambda$ with $p=2$ and $q<9a^2\lambda$ with $q$ is odd.
On the other hand, substituting $\lambda\leq ak$ into $k^6<(200/33)\lambda q^3$ gives
	\(
	33\lambda^5<200q^3a^6
	\).
	If $a\mid (q-2)_3$, we can further obtain \(33\lambda<200q^3\).
	Since $\lambda = a^m$, we can calculate the upper and lower bounds of $m$ for all situations, which is also listed in the table \ref{tab:7}.
		\begin{table}[htbp]
			\centering
            \caption{The upper and lower bounds of $m$ for possible $(a,e,p)$}
            \label{tab:7}
            \begin{tabular}{@{}cccc@{}}
			\toprule
			$(a,e)$ & $p$ & Lower bound on $m$ & Upper bound on $m$\\
			\midrule
			$(7,21)$ & $2$ & $6$ & $5$\\
			$(7,14)$ & $3$ & $5$ & $4$\\
			$(11,22)$ & $3$ & $8$ & $7$\\
			$(7,7)$ & $11,13,17,19,23$ & $6,7,8,8,9$ & $5,6,6,7,6$\\
			$(11,11)$ & $5,7$ & $5,7$ & $5,6$\\
			$(13,13)$ & $5,7$ & $6,8$ & $6,7$\\
			$(17,17)$ & $5$ & $7$ & $7$\\
			\bottomrule
		\end{tabular}
		\end{table}
	The remaining cases have $q=5^a$ and
	$(a,m)\in\{(11,5),(13,6),(17,7)\}$.
	Since $\nu_a(r)=1$, Lemma \ref{lem:3.2} (B) gives
	$a^{m-1}\mid (k)_6$. As $a\geq7$, at most one of $k-5,\ldots,k$ is
	divisible by $a$. Hence one of these six integers is a multiple of
	$d_1=a^{m-1}$.
	if there exist\(d_2\) such that \(d_2 \mid (q-2)_3\) and \(\gcd(d_2, o(\PSL(2,q),\mathcal{B}))=1\).
	Then, analogous to the previous case, analyze each value of $q$, we obtain the following Table \ref{tab:8}.

	\begin{table}[htbp]
		\centering
		\caption{Closest multiples in the remaining ordinary field degree cases	for $a\geq7$}
		\label{tab:8}
		\small
		\begin{tabular}{@{}rrrrrr@{}}
			\toprule
			$q$ & Upper bound on $k$ & $d_1$ & $d_2$ & Closest pair $(u_1,u_2)$ & $\min|u_1-u_2|$ \\
			\midrule
			$5^{11}$ & $69596$    & $14641$    & $709$  & $(43923,43958)$       & $35$   \\
			$5^{13}$ & $613293$   & $371293$   & $9587$ & $(371293,373893)$     & $2600$ \\
			$5^{17}$ & $32150529$ & $24137569$ & $19$   & $(24137569,24137562)$ & $7$    \\
			\bottomrule
		\end{tabular}
	\end{table}
Hence, the remnants are also excluded.
	
	\textbf{Case 2}: $\gamma=\ell$.
	
When $a\ne\ell$, by Lemma~\ref{lem:3.4}, we have $o(\PSL(2,q),\mathcal{B})$.
So $\nu_a(o(\PSL(2,q),\mathcal{B})) = 0$ and $a^{\nu_a(o(\PSL(2,q),\mathcal{B}))}=1$.
	Thus $\lambda\leq a^{\nu_a(o(\PSL(2,q),\mathcal{B}))}k=k$, and Lemma~\ref{lem:3.9} exclude this case.
	If $a=\ell$, then \eqref{eq:large-a-field-degree} gives $e=a$ or $2a$, so $\gcd(e,\ell\lambda)=a$.
	Lemma~\ref{lem:3.4} gives $a^{\nu_a(o(\PSL(2,q),\mathcal{B}))}\leq a$.
	The three possible field orders $2^a,3^a,2^{2a}$ are congruent to $2,3,4$ modulo $a$, respectively.
	Thus $a\mid (q-2)_3$, then by Lemma \ref{lem:3.2} (B), we have $m \le \nu_a(a^{\nu_a(o(\PSL(2,q),\mathcal{B}))})+\nu_a(k)-1$, which implies that $\lambda\leq a^{\nu_a(o(\PSL(2,q),\mathcal{B}))}k/a\leq k$.
Lemma~\ref{lem:3.9} again gives the contradiction.
\end{proof}

\subsection{$\lambda=2$ }

In this subsection we  prove the part of Theorem \ref{th:3.1} in which $\lambda=2$.

In the study of block-transitive Steiner $6$-designs \cite{Wang2}, through the action of an involution on the six-point set and blocks, we determine the number of blocks fixed by the involution.
When $\lambda=2$, an involution may interchange the two blocks containing a given $6$-subset.
We therefore use subgroups of order $3$ in place of involutions to count fixed blocks.
If a subgroup $C\le \PSL(2,q)$ of order $3$ stabilizes a six-point set $S$ setwise, its orbits on the two blocks containing $S$ can have length only one or three, so both blocks are fixed by $C$.
Let $z=|\PSL(2,q)_B|/o(\PSL(2,q),\mathcal{B})$
Then, we give two constraints on the parameter $z$.

\begin{lemma}\label{lem:3.13}
	For every characteristic-two case with $\lambda=2$, we have
	\begin{equation*}
		\frac43m^{3/2}<z<\frac32m^{3/2}.
	\end{equation*}
\end{lemma}
\begin{proof}
Suppose that $q$ is even, and let $m$ be the number of subgroups of order $3$ in $\PSL(2,q)_B$.
Elements of order three are semisimple and can lie only in tori of the same type, either split or nonsplit.
All subgroups of order three are conjugate in $\PSL(2,q)$.
And by the classification of elements and cyclic subgroups of $\PSL(2,q)$ (see \cite{Garion1} and \cite{Buekenhout}), we further have if $q\equiv 1\pmod 3$, then $C$ is split, has two fixed points, and $|N_{\PSL(2,q)}(C)|=2(q-1)$.
If $q\equiv 2\pmod 3$, then $C$ is nonsplit, has no fixed points, and $|N_{\PSL(2,q)}(C)|=2(q+1)$.


Perform double counting on $\mathcal{S}=\{(B,C)\mid
C\leq \PSL(2,q),|C|=3,B\in \mathcal{B}\}$ where $C$ stabilizes $B$, we get the number of blocks fixed by $C$ as
\begin{equation*}
|\Fix_{\mathcal{B}}(C)|=\begin{cases}
	2~o(\PSL(2,q),\mathcal{B})(q-1)m/|\PSL(2,q)_B|,&\text{split},\\
	2~o(\PSL(2,q),\mathcal{B})(q+1)m/|\PSL(2,q)_B|,&\text{nonsplit}.
\end{cases}
\end{equation*}
For a $C$-fixed block, let $\varepsilon$ be the number of $C$-fixed points it contains.
Since $k-\varepsilon\equiv0\pmod3$ and $0\le\varepsilon\le2$, this number is uniquely determined by $k\pmod3$ and in the nonsplit case, there is not fixed point necessarily $\varepsilon=0$.
The number $n$ of three-point orbits on the full point set is $(q-1)/3$ or $(q+1)/3$.
The union of any two three-point orbits is contained in exactly two blocks, both fixed by $C$. Therefore
\begin{equation*}
|\Fix_{\mathcal{B}}(C)|\binom{(k-\varepsilon)/3}{2}=2\binom n2.
\end{equation*}
Substituting for $|\Fix_{\mathcal{B}}(C)|$ gives, respectively,
\begin{equation*}
 \frac{(k)_6}{(k-\varepsilon)(k-\varepsilon-3)}=2m(q-2)(q-3)
	\qquad\text{(split)},
\end{equation*}
\begin{equation*}
\frac{(k)_6}{(k-\varepsilon)(k-\varepsilon-3)}=2m(q-3)(q-4)
\qquad\text{(nonsplit)}.
\end{equation*}
By the definition of $z$, we further obtain
\begin{equation}\label{eq:25}
	z^2=2m^3C_q\frac{(k-\varepsilon)^3(k-\varepsilon-3)^3}{(k)_6},
\end{equation}
where
\begin{equation*}
	C_q=\begin{cases}
		(q-2)(q-3)/(q-4)^2,&\text{split},\\
		(q-3)(q-4)/(q-2)^2,&\text{nonsplit}.
	\end{cases}
\end{equation*}	

On the one hand, for $k\geq 101$, we have $(3k-7)/(k-2)(k-5)<\frac1{30}$.
Hence,
\begin{equation*}
\frac{(k)_6}{(k-2)^3(k-5)^3}=(1+\frac{3k-10}{(k-2)(k-5)})(1+\frac{3k-7}{(k-2)(k-5)})<(\frac{31}{30})^2,
\end{equation*}
which means
$\frac{(k-2)^3(k-5)^3}{(k)_6}>\left(\frac{30}{31}\right)^2$.
On other hand, for $k\geq 101$, we also have $\frac{6k-20}{k(k-3)}<\frac3{49}$.
And then
\begin{equation*}
\frac{(k)_6}{k^3(k-3)^3}=(1+\frac{2}{k(k-3)})(1-\frac{6k-20}{k(k-3)})>(1-\frac{6k-20}{k(k-3)})>\frac{46}{49}.
\end{equation*}
 Thus $\frac{k^3(k-3)^3}{(k)_6}<\frac{49}{46}$.
Since $\varepsilon\in\{0,1,2\}$, we have $(k-2)(k-5)\le (k-\varepsilon)(k-\varepsilon-3)\le k(k-3)$.	
Then
\begin{equation*}
\left(\frac{30}{31}\right)^2<\frac{(k-2)^3(k-5)^3}{(k)_6}\le\frac{(k-\varepsilon)^3((k-\varepsilon-3))^3}{(k)_6}\le\frac{k^3(k-3)^3}{(k)_6}<\frac{49}{46}.
\end{equation*}
And by Lemma \ref{lem:3.2}, we have $q\ge20001$.
Hence $\frac{34}{35}<C_q<\frac{103}{100}$.
Therefore, according to equation \ref{eq:25}, we obtain $\frac43m^{3/2}<z<\frac32m^{3/2}$.
\end{proof}

\begin{lemma}\label{lem:3.14}
	For every characteristic-three case with odd $e$, we have
	\begin{equation*}
		z^2=\frac{c^3}{16}\left(1-\frac1{(q-3)^2}\right)\frac{(k-\varepsilon)^3(k-\varepsilon-3)^3}{(k)_6}.
	\end{equation*}
\end{lemma}

\begin{proof}
Suppose that $q=3^e$ with $e$ odd.
Take $C=\langle \tau\rangle,
\tau:x\mapsto x+1$, is a permutation in $\PSL(2,q)$.
Since $C$ is a group of order $3$, its unique common
fixed point on the projective line is $\infty$.
Thus every element of $N_{\PSL(2,q)}(C)$ must fix $\infty$ and
hence has the form
\(
g:x\mapsto ax+b,
 a\in\mathbb F_q^*, b\in\mathbb F_q.
\)
Since
\(
g\tau g^{-1}:x\mapsto x+a
\),
$g$ normalizes $C$ if and only if
$a\in\mathbb F_3^*=\{1,-1\}$.
Furthermore $a$ must be a square because $g\in T$.
Since $-1$ is nonsquare, it follows that $a=1$.
Hence $|N_{\PSL(2,q)}(C)|=q$.
And all subgroups of order three are conjugate in $T$.

Let $c$ be the number of nonidentity elements of order three in $\PSL(2,q)_B$.
So $\PSL(2,q)_B$ has $c/2$ subgroups of order three.
We now perform double counting on the set $\{(B,C)\mid  B\in\mathcal B, C\leq \PSL(2,q)_B, |C|=3\}$.
Then the number of fixed blocks is
\[
|\Fix_{\mathcal{B}}(C)|=\frac{o(\PSL(2,q),\mathcal{B})qc}{2|\PSL(2,q)_B|}.
\]
The group $C$ has one fixed point and $q/3$ three-point orbits. The number $\varepsilon$ for a fixed block is zero or one and is uniquely determined by $k\pmod3$.
Then, double counting the pairs $(S,B)$, where $S$ is
a six-point set and $B$ is a $C$-fixed block containing
$S$, gives
\[
|\Fix_{\mathcal{B}}(C)|\frac{(k-\varepsilon)(k-\varepsilon-3)}{18}=2\binom{q/3}{2}=\frac{q(q-3)}9.
\]
Hence, by Lemma \ref{lem:3.2}, we obtain
\begin{equation*}
	o(\PSL(2,q),\mathcal{B})(k-\varepsilon)(k-\varepsilon-3)c=4h(q-3),
\end{equation*}
and
\begin{equation*}
\frac{ (k)_6}{(k-\varepsilon)(k-\varepsilon-3)}=c(q-2)(q-4).
\end{equation*}
Therefore, by the definition of $z$, we have
\begin{equation*}
	z^2=\frac{c^3}{16}\left(1-\frac1{(q-3)^2}\right)\frac{(k-\varepsilon)^3(k-\varepsilon-3)^3}{(k)_6}.
\end{equation*}
\end{proof}

Now, we complete the proof of Theorem \ref{th:3.1} for the case $\lambda=2$.

\begin{proposition}\label{pro:2}
Let $\PSL(2,q)\unlhd G\leq\PGaL(2,q)$.
Then there is no non-trivial $G$-block-transitive $6$-$(v,k,2)$ designs.
\end{proposition}

\begin{proof}
We divide the discussion into two cases according to the value of $q$

\vspace{2mm}

\textbf{Case 1}: $q$ is odd.

\vspace{2mm}

At first, assume that $q\equiv1\pmod4$.
Here $\gamma=1$.
If $q\equiv5\pmod8$, then $e$ is odd.
By Lemma \ref{lem:3.4}, we have $o(\PSL(2,q),\mathcal{B})\le2$.
And by Lemma~\ref{lem:3.3}, we have $6\mid |\PSL(2,q)_B|$.
But by Lemma \ref{lem:3.2} (D), we obtain $\delta |\PSL(2,q)_B|<6~o(T,\mathcal{B})$.
Hence $|\PSL(2,q)_B|<3~o(\PSL(2,q),\mathcal{B})\le6$, a contradiction.
If $q\equiv1\pmod8$, then $o(\PSL(2,q),\mathcal{B})\le4$.
Similarly, by Lemma~\ref{lem:3.3}, we have $12\mid |\PSL(2,q)_B|$.
But by Lemma \ref{lem:3.2} (D), we have $2|\PSL(2,q)_B|<24$, again a contradiction.

Now, we assume $q\equiv3\pmod4$.
If $\gamma=1$, then since an even power of an odd prime cannot be congruent to $3$ modulo $4$, we have $e$ is odd.
According to Lemma \ref{lem:3.2}(D) and Lemma \ref{lem:3.3}, we have $2|\PSL(2,q)_B|<6~o(T,\mathcal{B})$ and $3\mid |\PSL(2,q)_B|$.
Hence, $o(\PSL(2,q),\mathcal{B}) = 2$ and $|\PSL(2,q)_B|=3$.
Let $A=G/\PSL(2,q)$, and $I$ be the image of $G_B$ in $A$, as in the proof of Lemma \ref{lem:3.2}.
Obviously, $A\le C_2\times C_e$. By the proof of Lemma \ref{lem:3.2}, $I$ has index two, so $I$ is the subgroup of $A$ with odd order.
The group $A$ contains the unique element of order two other than the field automorphism, whose inverse image in $G$ contains $N=\operatorname{PGL}(2,q)$.
The group $N$ is transitive on $A/I$, hence already transitive on all blocks, and $N_B=\PSL(2,q)_B$ has order $3$.
In $N$, the maps $x\mapsto-x$ and $x\mapsto1/x$ generate a Klein four-group and stabilize
\begin{equation*}
S=\{0,\infty,a,-a,a^{-1},-a^{-1}\}.
\end{equation*}
Choose $a\ne0,\pm1$.
Since $q\equiv3\pmod4$, there is no solution to $a^2=-1$.
So the six points are distinct.
Through the same double count as Lemma~\ref{lem:3.3} to the block-transitive group $N$,
we obtain $4\mid|N_B|\lambda=6$, a contradiction.

If $\gamma = \ell$, that is $p=3$, $e=\ell^s$, $\ell\ge7$.
By Lemma \ref{lem:3.4},  we have $o(\PSL(2,q),\mathcal{B})\mid2\ell$.
As $o(\PSL(2,q),\mathcal{B})\leq 2$ have already been excluded, we have $o(\PSL(2,q),\mathcal{B})\ge\ell$ and $h<3o(\PSL(2,q),\mathcal{B})\le6\ell$.
Hence $3\mid |\PSL(2,q)_B|$.
By analyzing the Dickson's classification in a similar way to the Lemma \ref{lem:3.9}, we get that the Borel type reduces to be $E_{3^u}$ and $A_4$ is also possible.
Since $(k-\varepsilon)(k-\varepsilon-3)\ge (k-1)(k-4)$, andb$(k)_6/(k-1)(k-4)<(k-1)^2(k-4)^2$,
we obtain \[\frac{(k-\varepsilon)^3(k-\varepsilon-3)^3}{(k)_6}>1.\]
Then, by Lemma ~\ref{lem:3.14}, we have
\begin{equation*}
z>\frac3{16}c^{3/2},\qquad o(\PSL(2,q),\mathcal{B})<\frac{16|\PSL(2,q)_B|}{3c^{3/2}}.
\end{equation*}
If $\PSL(2,q)_B=E_{3^u}$, then $c=|\PSL(2,q)_B|-1$ and $|\PSL(2,q)_B|\ge3$.
Hence, $o(\PSL(2,q),\mathcal{B})<4\sqrt2<7$.
If $\PSL(2,q)_B=A_4$, then $|\PSL(2,q)_B|=12$, $c=8$, and
hence $o(\PSL(2,q),\mathcal{B})<2\sqrt2<7$.
Both contradict $o(\PSL(2,q),\mathcal{B})\ge\ell\ge7$.

\vspace{2mm}

\textbf{Case 2}: $q$ is even.

\vspace{2mm}

First, we exclude $o(\PSL(2,q),\mathcal{B})\le2$.
According to Lemma \ref{lem:3.2}(D) and Lemma \ref{lem:3.3}, we have $|\PSL(2,q)_B|<12$ and $3\mid |\PSL(2,q)_B|$.
So $|\PSL(2,q)_B|=3,6,9$.
At these orders, Dickson's classification gives only $C_3,S_3,C_9$, each with exactly one subgroup of order $3$, so $m=1$.
But $z=\frac{|\PSL(2,q)_B|}{o(\PSL(2,q),\mathcal{B})}\ge\frac{3}{2}$, contrary to the upper bound $z<\frac{3}{2}$ in Lemma \ref{lem:3.13}.

Next, $e=\ell^s$ and $\gamma=\ell$.
Then $o(\PSL(2,q),\mathcal{B})\mid\ell$.
And $o(\PSL(2,q),\mathcal{B})\leq 2$ have been excluded, so $o(\PSL(2,q),\mathcal{B})=\ell$ and $|\PSL(2,q)_B|<6\ell$.
Note that the Dickson types \cite{Dickson} satisfying $3\mid |\PSL(2,q)_B|$ reduce to torus cyclic and dihedral groups whose orders are divisible by three.
Furthermore, the torus whose order is divisible by $3$ can only arise from $q+1$ because $3\nmid q-1$.
Then, we also have $\nu_3(q+1) = 1$ and all other prime divisors at least $2\ell+1$.
If the order of one of the above subgroups of $\PSL(2,q)$ exceeds six and is divisible by three, then it is at least $3(2\ell+1)>6\ell$.
Hence only $\PSL(2,q)_B=C_3$ or $S_3$ is possible.
Thus $m=1$ and $|\PSL(2,q)_B|\le6$.
Therefore, $z\le\frac{6}{7}$, contrary to Lemma \ref{lem:3.13}.

Finally, $e=2\ell^s$ and $\gamma = \ell$.
By Lemma \ref{lem:3.4}, we have $o(\PSL(2,q),\mathcal{B})\mid2\ell$.
So $o(\PSL(2,q),\mathcal{B})=\ell$ or $2\ell$.
According to Lemma \ref{lem:3.2}(D), we get that $|\PSL(2,q)_B|<12\ell$.
Then, according to Dickson's subgroup classification of $\PSL(2,q)$.
We consider the possible cases for $\PSL(2,q)_B$ in turn.
Firstly, note that $\PSL(2,q)$ dose not contain  $S_4$ in even characteristic;
and a element abelian $2$-group has order not divisible by $3$.
Both cases can clearly be ruled out.
Secondly,  Cyclic or dihedral groups of order divisible by $3$ arise from $q-1$ and have a unique subgroup of order three, so $m=1$.
If $|\PSL(2,q)_B|>6$, an additional prime divisor $d\ge2\ell+1$ gives $|\PSL(2,q)_B|\ge3d>6\ell$, and hence $z>3$.
If $|\PSL(2,q)_B|\le6$, then $z\le\frac{6}{7}$. Both cases contradict Lemma \ref{lem:3.13}.
For the Borel type $E_{2^u}:C_c$, we have $3\mid c$ for $3\mid |\PSL(2,q)_B|=c 2^u$, and $2^u<4\ell$ for $3\cdot2^u\leq |\PSL(2,q)_B|< 12 l$.
Since $2^\ell>4\ell$, we have $u<\ell$, so $\gcd(u,e)\le2$, and consequently $c=3$ and $u$ is even. Write $m=2^u\ge4$, so $|\PSL(2,q)_B|=3m$.
The case $A_4$ is included when $m=4$.
Together with Lemma \ref{lem:3.13} and $z=3m/o(T,\mathcal{B})$, we obtain
\begin{equation*}
o(\PSL(2,q),\mathcal{B})<\frac9{4\sqrt m}\le\frac98<2,
\end{equation*}
contrary to $o(\PSL(2,q),\mathcal{B})\ge\ell\ge7$.
If $\PSL(2,q)_B=A_5$, then $|\PSL(2,q)_B|=60$ and $m=10$, and the same proposition gives
\begin{equation*}
o(\PSL(2,q),\mathcal{B})<\frac{45}{10\sqrt{10}}<2,
\end{equation*}
again a contradiction.
At last, subfield degrees one and two give $S_3$ and $A_5$, respectively, which have already been ruled out.
Every other subfield degree is at least $\ell$, giving order at least $2^\ell(2^{2\ell}-1)>12\ell$, contrary to $|\PSL(2,q)_B|<12\ell$.

Combining the above, we conclude that $\lambda=2$ is also impossible.
\end{proof}

In conclusion, combining Propositions \ref{pro:3}, \ref{pro:5},\ref{pro:7} and \ref{pro:2} completes the proof of Theorem \ref{th:3.1}.

\section{Cameron-Praeger conjecture with $G$ is of affine type}\label{sec:4}
In this section, we consider the affine case of the Cameron-Praeger conjecture.

Let $\mathcal{D}=(\mathcal{P},\mathcal{B})$ be a non-trivial $G$-block-transitive $6$-$(v,k,\lambda)$.
According to Cameron and Praeger\cite{Cameron1}, for the case of affine type, we only need to consider the case $G\cong\AGL(d,2)$.
And in this case, we have $\mathcal{P}=V=\mathbb{F}_2^d$ and $v=2^d$.
Then, we obtain the following result:		
\begin{theorem}\label{th:4.1}
Then there is no non-trivial $\AGL(d,2)$-block-transitive $6$-$(v,k,\lambda)$ design with $\lambda$ is odd or $\lambda\equiv2~(\mod~4)$.
\end{theorem}
	
Before proceeding with the proof of the theorem, we introduce notation for several parameters to make the subsequent exposition clearer.

For a nonempty subset $B\subseteq V$, define its space of translation periods by
\begin{equation*}
\operatorname{Per}(B)=\{a\in V:B+a=B\}.
\end{equation*}
This is a linear subspace of $V$. For each $a\in V\setminus\{0\}$, let $n_a(B)=\frac12|B\cap(B+a)|$.
Since translation by $a$ partitions the points of $B\cap(B+a)$ into disjoint pairs, $n_a(B)$ is a non-negative integer, equal to the number of unordered pairs of points of $B$ with direction $a$.
We abbreviate it to $n_a$ when no confusion can arise.
Let $P(B)$ denote the number of affine planes contained in $B$, and let $R(B)$ denote the number of six-element subsets of $B$ whose affine span has dimension $3$.

\begin{lemma}\label{lem:4.2}
	If $B\subseteq V$, then
	\begin{align*}
		\sum_{a\ne0}n_a&=\binom{|B|}{2},\\
		\sum_{a\ne0}\binom{n_a}{2}&=3P(B),\\
		\sum_{a\ne0}\binom{n_a}{3}&=R(B).
	\end{align*}
Moreover, if $B$ is a block of a block transitive $6$-design under an affine group, then
	\begin{equation*}
		P(B)=\frac{\binom{k}{4}}{v-3},
		\qquad
		R(B)=\frac{15\binom{k}{6}}{(v-3)(v-5)}.
		\label{eq:3-4}
	\end{equation*}
\end{lemma}

\begin{proof}
At first, note that every unordered pair of points has a unique nonzero direction, which gives $\sum_{a\ne0}n_a=\binom{|B|}{2}$ immediately.
Any two distinct pairs with the same direction $\{x, x+a\}$, $\{y, y+a\}$, they are necessarily disjoint, so we have $\{x, x+a, y, y+a\}$.
Let $b=y-x$,  we obtain $\{x, x+a, x+b, x+a+b\} = x+\langle a,b\rangle$.
Then, their union is an affine plane.
Conversely, an affine plane over $\mathbb{F}_2$ has three nonzero directions, each of which gives a unique decomposition into two pairs.
Hence,
\begin{equation*}
\sum_{a\ne0}\binom{n_a}{2}=3P(B).
\end{equation*}
	
Next, take any three distinct pairs with the same nonzero direction $a$:
\begin{equation*}
\{x_1, x_1+a\},~~~~\{x_2, x_2+a\},~~~~\{x_3, x_3+a\}.
\end{equation*}
They are pairwise disjoint and their union is a six-element set $S$.
After taking the quotient by that direction, we obtain three distinct image points.
Note that the affine span of any three distinct points in an affine space over $\mathbb{F}_2$ has dimension $2$.
Thus the affine span of the six points has dimension $3$.
Conversely, suppose that a six-element set $S$ has a three-dimensional affine span $A$.
Since $|A|=8$, there exist distinct $x,y\in A$ such that $S=A\setminus\{x,y\}$.
Translation by $x+y$ preserves $A$ and interchanges $x$ and $y$,  it therefore preserves $S$ and partitions it into three pairs.
Moreover, $x+y$ is the unique nonzero period of $S$.
Indeed, the period group $\operatorname{Per}(S)=\{g\in V:S+g=S\}$ acts freely on $S$, so its order divides $6$.
Since $\operatorname{Per}(S)$ is a linear subspace of $V$ over $\mathbb{F}_2$, its order is a power of $2$.
It also contains the nonzero vector $x+y$, so its order must be $2$.
Thus, each six-element set with a three-dimensional affine span determines a unique nonzero direction and a unique partition into three pairs with that direction.
Hence each such set is counted exactly once in
\begin{equation*}
\sum_{a\ne0}\binom{n_a}{3}.
\end{equation*}
	
If $B=V$. There are $v/2$ pairs in each nonzero direction, so
	\begin{align*}
		P(V)&=\frac{v-1}{3}\binom{v/2}{2}
		=\frac{v(v-1)(v-2)}{24},\\
		R(V)&=(v-1)\binom{v/2}{3}
		=\frac{v(v-1)(v-2)(v-4)}{48}.
	\end{align*}
Now let $B$ be a block of the design, and let $b$ denote the total number of blocks.
Since the design admits a block-transitive group of affine transformations, and affine transformations map planes to planes and preserve the dimension of affine spans, $P(B)$ and $R(B)$ are independent of the choice of $B$.
Double-counting incidences between planes and blocks, we obtain
\begin{equation*}
	bP(B)=\lambda_4P(V).
\end{equation*}
At the same time, by Lemma~\ref{lem:2.1}, we have
\begin{equation*}
	b\binom{k}{4}=\lambda_4\binom{v}{4}.
\end{equation*}
	Dividing yields $P(B)=\binom{k}{4}/(v-3)$.
Similarly, we have
\begin{equation*}
	bR(B)=\lambda R(V),
	\qquad
	b\binom{k}{6}=\lambda\binom{v}{6},
\end{equation*}
from which we obtain $R(B)=\frac{15\binom{k}{6}}{(v-3)(v-5)}$.
\end{proof}

\begin{lemma}\label{lem:4.3}
Let $B$ be a block of an affine block-transitive $6$-design, and suppose that $7\le k=|B|\le v/2$.
Then $\operatorname{Per}(B)=\{0\}$.
\end{lemma}

\begin{proof}
Suppose, to the contrary, that $B+h=B$ for some $h\ne0$.
Then $B$ is the union of some sets of two points.
Write  $v=2u$ and $k=2m$, and let
\begin{equation*}
\pi:V\longrightarrow V/\langle h\rangle
\end{equation*}
be the quotient map.
There is an $m$-element subset $C\subseteq V/\langle h\rangle$ such that $B=\pi^{-1}(C)$.
For each nonzero vector $\bar a$ in the quotient, define
\begin{equation*}
n'_{\bar a}=\frac12|C\cap(C+\bar a)|.
\end{equation*}
If $a$ is a lift of $\bar a$, then $B+a = \pi^{-1}(C+\bar{a})$, and hence
\begin{equation*}
B\cap(B+a) = \pi^{-1}(C\cap(C+\bar{a})).
\end{equation*}
Since each element of $V/\langle h\rangle$ has exactly two preimages under $\pi$, the two lifts $a$ and $a+h$ satisfy $n_a=n_{a+h}=2n'_{\bar a}$.
Also, $B+h=B$  gives $n_h=m$.
Combining Lemma~\ref{lem:4.2} with the identities
\begin{equation*}
	\binom{2z}{2}=4\binom{z}{2}+z,
	\qquad
	\binom{2z}{3}=8\binom{z}{3}+4\binom{z}{2},
\end{equation*}
we obtain
\begin{align*}
		3P(B)
		&=\binom{n_h}{2}+\sum_{\bar a\ne0}(\binom{n_{a}}{2}+\binom{n_{a+h}}{2})\\
		&=\binom{m}{2}+2\sum_{\bar a\ne0}\binom{2n'_{\bar a}}{2}\\
		&=\binom{m}{2}+8\sum_{\bar a\ne0}\binom{n'_{\bar a}}{2}
		+2\sum_{\bar a\ne0}n'_{\bar a}\\
		&=3\binom{m}{2}+24P(C),
\end{align*}
	and
\begin{align*}
		R(B)
		&=\binom{m}{3}+2\sum_{\bar a\ne0}\binom{2n'_{\bar a}}{3}\\
		&=\binom{m}{3}+16R(C)+24P(C).
\end{align*}
	Thus
\begin{equation}
		P(B)=\binom{m}{2}+8P(C),
		\qquad
		R(B)=\binom{m}{3}+24P(C)+16R(C).
		\label{eq:3-6}
\end{equation}
For convenience, set
\begin{equation*}
	A_0=\binom{m}{2},
	\qquad
	A_1=\binom{m}{3},
	\qquad
	U=\frac{\binom{2m}{4}}{2u-3},
	\qquad
	W=\frac{15\binom{2m}{6}}{(2u-3)(2u-5)}.
\end{equation*}
Then, by Lemma~\ref{lem:4.2} and Equation \eqref{eq:3-6}, we have
\begin{equation*}
	P(C)=\frac{U-A_0}{8},
	\qquad
	R(C)=\frac{W-A_1-3U+3A_0}{16}.
\end{equation*}
For $j=1,2,3$, let
\begin{equation*}
	S_j=\sum_{\bar a\ne0}(n'_{\bar a})^j.
\end{equation*}
Using Lemma~\ref{lem:4.2}, the identities $z^2=z+2\binom{z}{2}$ and $z^3=z+6\binom{z}{2}+6\binom{z}{3}$,
and the preceding expressions for $P(C)$ and $R(C)$, we obtain
\begin{equation*}
		\begin{aligned}
			S_1&=A_0,\\
			S_2&=A_0+6P(C)=\frac{A_0+3U}{4},\\
			S_3&=A_0+18P(C)+6R(C)
			=\frac{-A_0+9U+3W-3A_1}{8}.
		\end{aligned}
		\label{eq:3-7}
\end{equation*}
Consequently,
\begin{equation}\label{eq:3-8}
		16(S_1S_3-S_2^2)
		=12A_0U+6A_0W-3A_0^2-6A_0A_1-9U^2.
\end{equation}
To determine its sign, let $x=2m-1$ and $y=2u-3$. Expanding the binomial coefficients gives
\begin{equation*}
	\frac{U}{A_0}=\frac{x(x-2)}{3y},
	\qquad
	\frac{A_1}{A_0}=\frac{x-3}{6},
	\qquad
	\frac{W}{A_0}=\frac{(x-3)x(x-2)(x-4)}{6y(y-2)}.
\end{equation*}
Substituting these into \eqref{eq:3-8}, we obtain
\begin{align*}
		\frac{16(S_1S_3-S_2^2)}{A_0^2}
		&=\frac{4x(x-2)}{y}
		+\frac{(x-3)x(x-2)(x-4)}{y(y-2)}
		-x-\frac{x^2(x-2)^2}{y^2}\\
		&=\frac{x}{y^2(y-2)}
		\bigl[-y^3+(4x-6)y^2+(-5x^2+14x-8)y+2x(x-2)^2\bigr]\\
		&=-\frac{x(y-x)(y-x+2)(y-2x+4)}{y^2(y-2)}.
\end{align*}
Substituting back for $x,y$ gives
\begin{equation}
		S_1S_3-S_2^2
		=-\frac{m^2(m-1)^2(2m-1)(u-m)(u-m-1)(2u-4m+3)}
		{16(2u-5)(2u-3)^2}.
		\label{eq:3-9}
\end{equation}
Since $m\ge4$ and $u\ge2m$, all factors in the numerator and
denominator of the fraction in \eqref{eq:3-9} are positive.
In particular, $2u-4m+3\ge3$.
Thus $S_1S_3-S_2^2<0$.
However, the Cauchy--Schwarz inequality gives
\begin{equation*}
	S_2^2
	=\left(\sum_{\bar a\ne0}(n'_{\bar a})^{1/2}(n'_{\bar a})^{3/2}\right)^2
	\le S_1S_3.
\end{equation*}
This contradicts \eqref{eq:3-9}. Hence $\operatorname{Per}(B)=\{0\}$.	
\end{proof}

\begin{corollary}\label{cor:4.4}
Let $\mathcal{D}=(\mathcal{P},\mathcal{B})$ be a non-complete
affine block-transitive $6$-design.
Then no block has a nonzero translation period.
Moreover, if $G=\operatorname{AGL}(d,2)$ acts transitively on $\mathcal{B}$ as a group of automorphisms of $\mathcal{D}$,
let $T$ be its translation subgroup. For any block
$B\in\mathcal{B}$, let $H$ be the image of $G_B$ under the
natural projection $G\to\operatorname{GL}(d,2)$. Then
\begin{equation*}
    T\cap G_B=1,
    \qquad
    G_B\cong H,
    \qquad
    b=v[\operatorname{GL}(d,2):H].
\end{equation*}
\end{corollary}

\begin{proof}
Both a block and its complement have size at least $7$.
The complements of the blocks form a non-complete $6$-design on which the same group acts block-transitively.
The first assertion follows from Lemma~\ref{lem:4.3} and the equality $\operatorname{Per}(V\setminus B)=\operatorname{Per}(B)$.

When $G=\operatorname{AGL}(d,2)$, let $\pi\colon G\to\operatorname{GL}(d,2)$ be the natural projection.
The kernel of $\pi|_{G_B}$ is $T\cap G_B$, which corresponds to $\operatorname{Per}(B)$ under the natural identification of $T$ with the additive group of $V$.
By the first assertion, we have $T\cap G_B=1$.
Thus $\pi|_{G_B}$ is an isomorphism from $G_B$ onto its image $H$.
By the orbit--stabilizer formula,
\begin{equation*}
    b=\frac{|G|}{|G_B|}
     =\frac{v|\operatorname{GL}(d,2)|}{|H|}
     =v[\operatorname{GL}(d,2):H].
\end{equation*}
\end{proof}

Let \(e_1,\ldots,e_r\) be the standard basis of \(\mathbb F_2^r\), with dual basis \(e_1^*,\ldots,e_r^*\), so that \(e_i^*(x_1,\ldots,x_r)=x_i\).
Let \(U_r\) denote the full upper unitriangular subgroup of \(\mathrm{GL}(r,2)\), and \(E_{ij}\) denote the standard matrix unit. We write
\begin{equation*}
\operatorname{End}_{U_r}(\mathbb F_2^r)
=
\{F\in\operatorname{End}_{\mathbb F_2}(\mathbb F_2^r):Fg=gF\text{ for all }g\in U_r\}
\end{equation*}
for the endomorphism algebra commuting with \(U_r\).

The following two lemmas characterize, respectively, the commutant of the natural linear action of the upper unitriangular group $U_r$ and the action of an affine group with linear part $U_r$ on an invariant hyperplane and its complement.

\begin{lemma}\label{lem:4.5}
For $r\ge2$,
\begin{equation*}
	\operatorname{End}_{U_r}(\mathbb{F}_2^r)
	=\{\alpha I+\beta E_{1r}:\alpha,\beta\in\mathbb{F}_2\}.
\end{equation*}
\end{lemma}

\begin{proof}
Suppose that $F=(f_{ab})$ commutes with every element of $U_r$.
For each $1\le i<j\le r$, we have $I+E_{ij}\in U_r$, and hence
\begin{equation*}
    FE_{ij}=E_{ij}F.
\end{equation*}
Comparing the $(a,j)$ entries for $a\ne i$ gives $f_{ai}=0$.
Thus all off-diagonal entries in columns $1,\ldots,r-1$ vanish.
Similarly, comparing the $(i,b)$ entries for $b\ne j$ gives $f_{jb}=0$, so all off-diagonal entries in rows $2,\ldots,r$ vanish.
Therefore,the only possibly nonzero off-diagonal entry is $f_{1r}$.
Comparing the $(i,j)$ entries of $FE_{ij}$ and $E_{ij}F$ yields $f_{ii}=f_{jj}$ for every $i<j$.
Thus all diagonal entries of $F$ are equal, so $F=\alpha I+\beta E_{1r}$.
Conversely, since both $I$ and $E_{1r}$ commute with every element of $U_r$, so does every matrix of the form $\alpha I+\beta E_{1r}$.
\end{proof}

\begin{lemma}\label{lem:4.6}
Let $r\ge4$, and suppose that the linear part of $K$ is isomorphic to $U_r$.
Set
\begin{equation*}
	W_0=\langle e_1,\ldots,e_{r-1}\rangle,
	\qquad
	N=\{I+ue_r^*:u\in W_0\}\mathrel{\triangleleft}U_r.
\end{equation*}
Let $\widehat N$ be the inverse image of $N$ in $K$.
Then there exist $\alpha,\beta\in\mathbb{F}_2$ such that $K$ preserves the hyperplane
\begin{equation*}
	A_\alpha=\{x\in\mathbb{F}_2^r:x_r=\alpha\}.
\end{equation*}
Moreover, $\widehat N$ acts transitively on $\mathbb F_2^r\setminus A_\alpha$ and induces on $A_\alpha$ the group
generated by the translation $x\mapsto x+\beta e_1$.
If $\beta=0$, the linear part of the group induced by $K$ on $A_\alpha$ is  isomorphic to $U_{r-1}$.	
\end{lemma}

\begin{proof}

There is a unique map $f:U_r\to\mathbb{F}_2^r$ such that
\begin{equation*}
	K=\{x\mapsto gx+f(g):g\in U_r\}.
\end{equation*}
The group law in $K$ gives the cocycle identity
\begin{equation}\label{eq:3-10}
		f(gh)=f(g)+gf(h).
\end{equation}
By Lemma \ref{lem:4.5}, $z=I+E_{1r}$ lies in $Z(U_r)$.
Write $a=f(z)$.
Since $gz=zg$ for every $g\in U_r$, applying \eqref{eq:3-10} to both products and comparing the
resulting expressions gives
\begin{equation}\label{eq:3-11}
		(g-I)a=(z-I)f(g)=f(g)_r e_1.
\end{equation}
For $2\le i<j\le r$, taking $g=I+E_{ij}$ in \eqref{eq:3-11} gives $a_j e_i=f(g)_r e_1$.
Since $e_i$ and $e_1$ are linearly independent, $a_j=0$.
Taking $i=2$ and letting $j$ range from $3$ to $r$, we obtain $a_3=\cdots=a_r=0$.
Thus $a=\alpha e_1+\beta_0e_2$.
Taking $s=I+E_{12}$ in \eqref{eq:3-11}, we obtain
\begin{equation*}
    \beta_0e_1=(s-I)a=f(s)_r e_1,
\end{equation*}
and hence $\beta_0=f(s)_r$.
	
Moreover, take $t=I+E_{r-1,r}$. Since $r\ge4$, we have $st=ts$, so the cocycle identity gives $f(t)_2e_1=f(s)_re_{r-1}$.
The two basis vectors are distinct, so $f(s)_r=\beta_0=0$.
Thus $a=\alpha e_1$.
Since $U_r$ fixes $\langle e_1\rangle$ pointwise,  \eqref{eq:3-11} further yields $(g-I)a = g\alpha e_1-Ia = \alpha ge_1-Ia = \alpha e_1-a = 0$.
So
\begin{equation*}
		f(g)_r=0\qquad(g\in U_r).
\end{equation*}
Both the linear map $x\mapsto gx$ and the translation $x\mapsto x+f(g)$ leave the last coordinate unchanged. Hence $K$ preserves each hyperplane $x_r=c$.
	
For $u\in W_0$, let $n_u=I+ue_r^*$ and $F(u):=f(n_u)$.
Since $f(g)_r=0$ for every $g\in U_r$, we have $F(u)\in W_0$.
For every $x\in W_0$, we have $e^*_r(x)=x_r = 0$, so $n_u(x) = x+u e^*_r(x) = x$.
Thus $N$ fixes $W_0$ pointwise.
Moreover, $n_un_v=n_{u+v}$ for all $u,v\in W_0$.
Applying the cocycle identity \eqref{eq:3-10} and using $F(v)\in W_0$, we obtain
\begin{equation*}
F(u+v)=f(n_un_v)=F(u)+n_uF(v)=F(u)+F(v).
\end{equation*}
Therefore, $F$ is a linear map on $W_0$.
	
For $A\in U_{r-1}$, let $g=\operatorname{diag}(A,1)$.
Note that $gn_ug^{-1} = n_{Au}$ and Equation~\eqref{eq:3-10} gives $f(g^{-1})=-g^{-1}f(g)$, so we have $f(gn_ug^{-1})=gf(n_u)+(I-gn_ug^{-1})f(g)$.	
Since $f(g)\in W_0$ and $gn_ug^{-1}=n_{Au}$ fixes $W_0$ pointwise, the second term on the right-hand side vanishes. Therefore
\begin{equation*}
	F(Au)=AF(u).
\end{equation*}
By Lemma~\ref{lem:4.5}, there exist $\gamma,\beta\in\mathbb{F}_2$ such that $F=\gamma I+\beta E_{1,r-1}$.
On the other hand, $n_{e_1}=z = I+E_{1r}$, so $F(e_1)=f(z)=\alpha e_1$, and consequently $\gamma=\alpha$.
	
On the hyperplane $x_r=c$, the affine lift of $n_u$ acts as
\begin{equation*}
		x\longmapsto x+\bigl((c+\alpha)I+\beta E_{1,r-1}\bigr)u.
\end{equation*}
If $c\ne\alpha$, the coefficient matrix is $I+\beta E_{1,r-1}$.
Its square is $I$, so it is invertible.
As $u$ ranges over $W_0$, the translation vector ranges over $W_0$, so $\widehat N$ is transitive on this hyperplane.
If $c=\alpha$, the image of the map $u\mapsto\beta E_{1,r-1}u$ is precisely $\langle\beta e_1\rangle$.
	
Finally, suppose that $\beta=0$.
Then $\widehat N$ fixes $A_\alpha$ pointwise.
Identify $W_0$ with $A_\alpha$ by the affine map $y\mapsto y+\alpha e_r$.
If
\begin{equation*}
	g=\begin{pmatrix}A&u\\0&1\end{pmatrix}\in U_r,
\end{equation*}
then the linear part of its affine lift restricted to $A_\alpha$ is $A$.
Consequently, if the restriction is the identity, we must have $A=I$, that is, $g\in N$.
Conversely, $\widehat N$ is already known to fix $A_\alpha$ pointwise.
Thus the kernel of the action of $K$ on $A_\alpha$ is exactly $\widehat N$, and the image of the induced affine group under the linear-part homomorphism is exactly$U_{r-1}$.	
\end{proof}

\begin{lemma}\label{lem:4.7}
Let $\mathcal{D}=(\mathcal{P},\mathcal{B})$ be a non-complete $6$-design that is block-transitive under $G=\AGL(d,2)$.
For any block $B$, let $H$ be the image of $G_B$ under the natural projection $\AGL(d,2)\rightarrow\GL(d,2)$.
Then $[\GL(d,2):H]$ is even.
\end{lemma}

\begin{proof}
Set $c=[\GL(d,2):H]$ and suppose, to the contrary, that $c$ is odd.
Let $\pi:\AGL(d,2)\rightarrow\GL(d,2)$ be the natural projection.
By Corollary~\ref{cor:4.4}, the restriction of $\pi$ to $G_B$ is an isomorphism onto $H$.
Since $c$ is odd, every Sylow $2$-subgroup of $H$ is also a Sylow $2$-subgroup of $\GL(d,2)$.
Moreover,
\begin{equation*}
	|\GL(d,2)|_2=2^{0+1+\cdots+(d-1)}=|U_d|,
\end{equation*}
so $U_d$ is a Sylow $2$-subgroup of $\GL(d,2)$.
By the conjugacy of Sylow subgroups~\cite{Sylow}, after replacing $B$ by its image under a suitable element of $\GL(d,2)$, we may assume that $U_d\le H$.
Choose $B_0$ to have minimum cardinality among $B$ and $V\setminus B$, and set $k_0=|B_0|$.
Then $7\le k_0\le v/2$.
Since a set and its complement have the same setwise stabilizer, $G_{B_0}=G_B$.
Thus both $K$ and its subgroup $\widehat N$ preserve $B_0$.
Also, by Corollary~\ref{cor:4.4},
\begin{equation*}
\operatorname{Per}(B_0)=\operatorname{Per}(B)=\{0\}.
\end{equation*}
	
Now, apply Lemma~\ref{lem:4.6} to $K$.
	If $B_0$ meets the half of the affine space on which $\widehat N$ in that lemma is transitive, then $B_0$ must contain all $v/2$ points of that half, that is to say $k_0 \ge v/2$.
	Since $k_0\le v/2$, this would make $B_0$ a full affine hyperplane, which has nonzero translation periods, a contradiction.
	Therefore $B_0\subseteq A_\alpha$.
	If $k_0=v/2$, we have $B_0=A_\alpha$, also giving nonzero translation periods.
	Hence in fact $k_0<v/2$.
	If $\beta=1$ in the Lemma \ref{lem:4.6}, then $\widehat N$ induces the nonzero translation by $e_1$ on $A_\alpha$ and preserves $B_0$, again contradicting $\operatorname{Per}(B_0)=\{0\}$.
	Thus $\beta=0$. We therefore identifies the action induced by $K$ on $A_\alpha$ with an affine lift of $U_{d-1}$.
At each stage, let $w_0$ denote the size of the current affine space.
If $k_0\le w_0/2$, then $w_0\ge 2k_0\ge 14$. Since $w_0$ is a power of $2$, it follows that $w_0\ge 16$, so the current affine space has dimension at least $4$ and the lemma can be applied.
The preceding argument gives $k_0<w_0/2$ and allows us to replace the current space by an affine hyperplane containing $B_0$.
Since the size of the current space is halved at every step, the process eventually terminates in an affine subspace of size $w$.
The last reduction gives $k_0<w$, and the stopping condition gives $w<2k_0$. Since at least one reduction takes place, $w\le v/2$.
	
Finally, let $L$ be the direction space of this affine subspace.
So $|L|=w$.
All nonzero differences of points of $B_0$ lie in $L\setminus\{0\}$.
By the Cauchy--Schwarz inequality and Lemma~\ref{lem:4.2}, we obtain
\begin{align*}
		\binom{k_0}{2}^{\!2}
		&=\left(\sum_{a\in L\setminus\{0\}}n_a(B_0)\right)^2\\
		&\le(w-1)\sum_{a\in L\setminus\{0\}}n_a(B_0)^2\\
		&=(w-1)\left(\binom{k_0}{2}+\frac{6\binom{k_0}{4}}{v-3}\right).
\end{align*}
Dividing by $\binom{k_0}{2}>0$ and using $v\ge 2w$, we obtain
\begin{equation*}
	\frac{k_0(k_0-1)}{2(w-1)}
	\le1+\frac{(k_0-2)(k_0-3)}{2(v-3)}
	\le1+\frac{(k_0-2)(k_0-3)}{2(2w-3)}.
\end{equation*}
Multiplying both sides by $2(w-1)(2w-3)>0$ and simplifying, we obtain
\begin{equation}\label{eq:3-15}
		F(w,k_0):=(w-2)k_0^2+(3w-2)k_0-4w(w-1)\le0.
\end{equation}
For fixed $w\ge8$, the function $F(w,s)$ is strictly increasing for $s>0$.
If $w\ge16$, then $k_0>w/2$ gives
\begin{equation*}
	F(w,k_0)>F(w,w/2)=\frac{w(w^2-12w+12)}{4}>0,
\end{equation*}
since $w^2-12w+12=w(w-12)+12>0$.
If $w=8$, then $7\le k_0<w$ forces $k_0=7$, whereas
\begin{equation*}
	F(8,7)=6\cdot49+22\cdot7-4\cdot8\cdot7=224>0.
\end{equation*}
Since $w$ is a power of $2$ and $w>k_0\ge 7$, these two cases exhaust all possibilities.
In either case, we contradict \eqref{eq:3-15}.
Hence $c$ is even.
\end{proof}

\begin{proof}[Proof of Theorem~\ref{th:4.1}]

By Corollary~\ref{cor:4.4}, no block has a nonzero translation period, and the projection onto the linear part maps a block stabilizer isomorphically onto its image $H\leq\GL(d,2)$.
Moreover,
\begin{equation*}
	b=vc,
	\qquad
	c=[\operatorname{GL}(d,2):H].
\end{equation*}
Lemma~\ref{lem:4.7} further shows that $c$ is even.
By Lemma~\ref{lem:2.1},
\begin{equation*}
	vc\binom{k}{6}=\lambda\binom{v}{6}.
\end{equation*}
Since $v=2^d\ge16$,
\begin{align*}
		\nu_2\binom{v}{6}
		&=\nu_2(v)+\nu_2(v-2)+\nu_2(v-4)-\nu_2(6!)\\
		&=d+1+2-4=d-1.
\end{align*}
Taking $2$-adic valuations in the parameter identity gives
\begin{equation*}
	\nu_2(\lambda)=1+\nu_2(c)+\nu_2\binom{k}{6}
	\ge2+\nu_2\binom{k}{6}.
\end{equation*}
	In particular, $4\mid\lambda$.
\end{proof}

\section{Supplementary Remarks}
	We thank Professor Binzhou Xia at the University of Melbourne for communicating that his research group is also working on the Cameron–Preager conjecture, concentrating on the affine case.
	From the preliminary manuscript he kindly shared, his team has made considerable progress: the affine case is fully resolved when $d$ is small, and the problem is equivalent to checking a collection of divisibility conditions in number theory when $d$ is large.
	As their work is still unpublished, we do not report their explicit results here.
	
	Our treatment of the affine case in this paper adopts a distinct way, relying on exhaustive exclusion of possible \(\lambda\).
	Combining our arguments with their unpublished advances, we observe that our results on the affine case can be extended to $2^{41940}\mid\lambda$.
	However, the full conjecture on affine case remains open after this extension.
	Whether Professor Xia’s team has obtained a complete resolution on this case needs to await their formal publication.
	
	For the almost simple case, our method succeeds for some composite parameter values of $\lambda$, but the general case remains unresolved and calls for further exploration.
	We optimistically believe that we will eventually conquer the Cameron–Preager conjecture, this jewel in the realm of finite permutation groups and block designs, in the near future.
	
	
	\section*{Conflicts of Interest}
	The authors declare that there is no conflict of interest.
	
	\section*{Declaration}
	The authors declare that the Generative Artificial Intelligence was used for textual refinement and proofreading during manuscript preparation.
	The mathematical arguments and conclusions are developed entirely by the authors, and the authors bear all responsibility for the contents of the manuscript.
	
	\section*{Funding}
	
	Z. Huang is supported by the National Natural Science Foundation of China (Grant No. 12401020) and Natural Science Foundation of Hunan Provincial (Grant No.2026JJ60324).
	W.J. Liu is supported by the National Natural Science Foundation of China (Grant No. 12471022).

	\section*{Availability of data and materials}
	Data sharing not applicable to this article as no datasets were generated or analysed during
	the current study: the article describes entirely theoretical research.
	
	
	

	\pdfbookmark[1]{ References}{4}
\end{document}